\ifdefined\pdfminorversion\pdfminorversion=7\fi 

\documentclass{amsart}

\usepackage{amsmath,amssymb,amsthm,amscd,amsxtra}
\usepackage{amsfonts,amsbsy,mathrsfs}
\usepackage{mathtools}
\ifdefined\DeclareUnicodeCharacter\DeclareUnicodeCharacter{2011}{\mbox{-}}\fi
\usepackage{graphicx,float}
\usepackage{aliascnt}
\usepackage[hidelinks]{hyperref}
\usepackage[capitalize]{cleveref}

\allowdisplaybreaks[3]

\newcommand{\bib}[1]{\bibitem{#1}}

\theoremstyle{plain}

\newtheorem{theorem}{Theorem}[section]

\newaliascnt{lemma}{theorem}
\newtheorem{lemma}[lemma]{Lemma}
\aliascntresetthe{lemma}

\newaliascnt{proposition}{theorem}

\aliascntresetthe{proposition}

\newaliascnt{corollary}{theorem}
\newtheorem{corollary}[corollary]{Corollary}
\aliascntresetthe{corollary}

\newaliascnt{definition}{theorem}

\aliascntresetthe{definition}

\newaliascnt{assumption}{theorem}
\newtheorem{assumption}[assumption]{Assumption}
\aliascntresetthe{assumption}

\theoremstyle{definition}

\newaliascnt{example}{theorem}
\newtheorem{example}[example]{Example}
\aliascntresetthe{example}

\newaliascnt{algorithm}{theorem}

\aliascntresetthe{algorithm}

\newaliascnt{exercise}{theorem}

\aliascntresetthe{exercise}

\theoremstyle{remark}

\newaliascnt{remark}{theorem}
\newtheorem{remark}[remark]{Remark}
\aliascntresetthe{remark}

\numberwithin{equation}{section}

\Crefname{figure}{Figure}{Figures}
\crefname{assumption}{assumption}{assumptions}
\Crefname{assumption}{Assumption}{Assumptions}

\DeclareMathOperator{\Real}{Re}
\DeclareMathOperator{\Imag}{Im}
\DeclareMathOperator{\supp}{supp}
\DeclarePairedDelimiterX{\duality}[2]{\langle}{\rangle}{#1,#2}
\newcommand{\curl}{\mathrm{curl}}
\newcommand{\divv}{\mathrm{div}}
\newcommand{\abs}[1]{\left|#1\right|}
\newcommand{\norm}[1]{\left\lVert#1\right\rVert}
\newcommand{\tnorm}[1]{%
  \left\lvert\!\left\lvert\!\left\lvert #1
  \right\rvert\!\right\rvert\!\right\rvert%
}

\newcommand{\ba}{\mathbf{a}}
\newcommand{\bb}{\mathbf{b}}
\newcommand{\bc}{\mathbf{c}}
\newcommand{\bd}{\mathbf{d}}
\newcommand{\be}{\mathbf{e}}
\renewcommand{\bf}{\mathbf{f}}
\newcommand{\bg}{\mathbf{g}}

\newcommand{\bn}{\mathbf{n}}
\newcommand{\bp}{\mathbf{p}}
\newcommand{\bq}{\mathbf{q}}
\newcommand{\bu}{\mathbf{u}}
\newcommand{\bv}{\mathbf{v}}
\newcommand{\bw}{\mathbf{w}}
\newcommand{\bx}{\mathbf{x}}
\newcommand{\bz}{\mathbf{z}}
\newcommand{\bE}{\mathbf{E}}
\newcommand{\bF}{\mathbf{F}}
\newcommand{\bH}{\mathbf{H}}
\newcommand{\bI}{\mathbf{I}}

\newcommand{\bL}{\mathbf{L}}

\newcommand{\bV}{\mathbf{V}}
\newcommand{\bW}{\mathbf{W}}
\newcommand{\bzero}{\mathbf{0}} 
\newcommand{\bPi}{\boldsymbol{\Pi}}

\newcommand{\bphi}{\boldsymbol{\phi}}

\newcommand{\btau}{\boldsymbol{\tau}}

\newcommand{\beps}{\boldsymbol{\varepsilon}}
\newcommand{\bmu}{\boldsymbol{\mu}}
\newcommand{\bxi}{\boldsymbol{\xi}}

\newcommand{\cC}{\mathcal{C}}

\newcommand{\cN}{\mathcal{N}}

\newcommand{\cQ}{\mathcal{Q}}
\newcommand{\cRT}{\mathcal{RT}}
\newcommand{\cT}{\mathcal{T}}

\newcommand{\ii}{\mathbf{i}}

\newcommand{\Hcurl}[2][]{%
  \bH\if\relax\detokenize{#1}\relax\else_{#1}\fi
  (\curl\if\relax\detokenize{#2}\relax\else;#2\fi)}
\newcommand{\Hdiv}[2][]{%
  \bH\if\relax\detokenize{#1}\relax\else_{#1}\fi
  (\divv\if\relax\detokenize{#2}\relax\else;#2\fi)}

\newcommand{\ned}{N\'ed\'elec }
\newcommand{\QIE}{\boldsymbol \Pi_H^E}
\newcommand{\QIV}{\Pi_H^V}

\newcommand{\IdC}{\cC_{\infty}}
\newcommand{\IdEC}{\cC_{T,\infty}}
\newcommand{\aIdC}{\cC_{\infty}^{\star}}
\newcommand{\aIdEC}{\cC_{T,\infty}^{\star}}

\newcommand{\LC}{\cC_{T,\ell}}
\newcommand{\aLC}{\cC_{T,\ell}^{\star}}

\newcommand{\SF}{\mathrm{SF}}
\newcommand{\Ims}[1]{{#1}_{H, \mathrm{ms}}^{\infty}}
\newcommand{\aIms}[1]{{#1}_{H, \mathrm{ms}}^{\infty,\star}}
\title[LOD for high-frequency Maxwell equations]{Localized Orthogonal Decomposition for the Time-Harmonic Maxwell Equations with Large Wavenumbers}

\newcommand{\toprule}{\noalign{\hrule height .8pt\vskip 3pt}}
\newcommand{\midrule}{\noalign{\vskip 2pt\hrule height .4pt\vskip 2pt}}
\newcommand{\bottomrule}{\noalign{\vskip 3pt\hrule height .8pt}}

\newcommand{\Lms}[1]{{#1}_{H,\mathrm{ms}}^\ell}
\newcommand{\aLms}[1]{{#1}_{H,\mathrm{ms}}^{\ell,\star}}
\newcommand{\bs}{\mathbf{s}}

\numberwithin{figure}{section}
\numberwithin{table}{section}

\begin{document}

\author{Zihao Su}
\address{Department of Mathematics, Nanjing University, Jiangsu, 210093, China}
\email{652024210011@smail.nju.edu.cn}

\author{Dinghang Tan}
\address{School of Mathematical Sciences and Fujian Key Laboratory on Mathematical Modeling and High Performance Scientific Computing, Xiamen University, Fujian, 361005, China}
\email{dhtan@stu.xmu.edu.cn}

\author{Huangxin Chen}
\address{School of Mathematical Sciences and Fujian Key Laboratory on Mathematical Modeling and High Performance Scientific Computing, Xiamen University, Fujian, 361005, China}
\email{chx@xmu.edu.cn}

\author{Haijun Wu}
\address{Department of Mathematics, Nanjing University, Jiangsu, 210093, China}
\email{hjw@nju.edu.cn}

\begin{abstract}
We develop a localized orthogonal decomposition (LOD) method for heterogeneous Maxwell equations at large wavenumbers with perfect electric conductor (PEC), perfect magnetic conductor (PMC), or impedance boundary condition. We modify the lowest-order Falk--Winther projections to preserve discrete traces while retaining commutation with the gradient. Under the stated resolution, stability, and oversampling conditions, the energy error with a source $\bf\in\Hdiv{\Omega}$ satisfies
\[
 \tnorm{\bu-\Lms{\bu}}
 \lesssim H\norm{\bf}_{\Hdiv{\Omega}}
  +\mathcal B_H(\bf)
  +\frac{\beta^{l}}{\kappa\gamma(\kappa)}\norm{\bf}_{L^2(\Omega)} .
\]
Here $\bu$ is the exact solution and $\Lms{\bu}$ is the localized LOD solution on a coarse mesh of size $H$. The inf-sup stability scale is $\gamma(\kappa)$ at wavenumber $\kappa$. For PEC boundary condition, the boundary term $\mathcal B_H(\bf)$ vanishes. For PMC and impedance boundary conditions, we assume that $\bf\cdot\bn\in L^2(\partial\Omega)$. The corresponding boundary terms are $H^{1/2}\kappa^{-1}\norm{\bf\cdot\bn}_{\partial\Omega}$ and $H(\kappa\lambda)^{-1/2}\norm{\bf\cdot\bn}_{\partial\Omega}$, respectively. With sufficient oversampling, we obtain first-order convergence in $H$ without source correction for the problems with PEC and impedance boundary conditions. For all three boundary conditions, we prove exponential decay rate $\beta$ of the ideal element correctors independent of $\kappa$ and $H$. We also propose a preconditioner for the multiscale problem and give sufficient conditions for a uniform GMRES convergence rate independent of wavenumber and mesh sizes. Numerical experiments illustrate the theoretical results.
\end{abstract}
\maketitle

\section{Introduction}

Electromagnetic wave propagation underpins applications in microwave engineering, scattering, and photonic devices. For monochromatic excitation, the time-harmonic Maxwell equations describe the interaction of electromagnetic fields with the surrounding medium~\cite{hiptmair2002,monk2003}. In heterogeneous materials, the permittivity and permeability may vary on scales much smaller than the computational domain, whereas a large wavenumber $\kappa$ introduces rapid oscillations in the electromagnetic field. The coexistence of material and wavelength scales makes direct numerical simulation demanding. The discretization must capture both the fine material structure and the oscillatory wave field. Developing efficient methods for heterogeneous time-harmonic Maxwell equations is therefore an important task in computational electromagnetics.

Conforming \ned elements provide a standard discretization of Maxwell's equations~\cite{nedelec1980}. At high frequencies, pollution effects may require finer meshes than those needed for best approximation~\cite{chaumontfrelet2024b,melenk2024}. Multiscale methods reduce the cost of resolving material heterogeneity by incorporating fine-scale information into coarse-mesh problems. Examples include multiscale asymptotic expansions for periodic composites~\cite{cao2010} and heterogeneous multiscale methods for periodic or locally periodic media~\cite{ciarlet2017hmm,henning2016,verfurth2019hmm}. For coercive $\Hcurl{}$ problems, Chung and Li~\cite{chung2019} developed an adaptive generalized multiscale finite element method. Ma and Zhang~\cite{ma2025} used a multiscale spectral generalized finite element method. Recent work on indefinite time-harmonic Maxwell equations includes an edge multiscale method~\cite{wang2026}. For impedance boundary conditions, Zhong, Chung, and Jin~\cite{zhong2026} developed a multiscale Petrov--Galerkin method based on constrained energy minimization.

Localized orthogonal decomposition (LOD) requires neither periodicity nor scale separation~\cite{altmann2021}. Originally developed for elliptic problems~\cite{henning2014boundary,malqvist2011}, LOD has also been applied to high-frequency Helmholtz problems~\cite{gallistl2015helmholtz,peterseim2017}. Gallistl, Henning, and Verf{\"u}rth~\cite{gallistl2018} introduced LOD for $\Hcurl{}$ problems and proved first-order convergence for coercive Maxwell problems under perfect electric conductor (PEC) boundary condition. Verf{\"u}rth~\cite{verfurth2017} extended the analysis of ~\cite{gallistl2018} to the indefinite Maxwell problem with PEC boundary condition. However, the construction of a commuting projection satisfying the PEC boundary condition, as required by their analysis, was left open at the time. The extension to impedance boundary conditions was also identified as an open problem. Henning and Persson~\cite{henning2020} implemented LOD using the original Falk--Winther (FW) projection~\cite{falk2014} for perfect magnetic conductor (PMC) boundary condition. For sources with nonzero normal trace, they observed only half-order convergence in the coarse mesh size $H$ under both PMC and PEC boundary conditions~\cite[Sections~5.2 and 5.4]{henning2020}.

A central issue in the design of LOD methods for Maxwell's equations is the choice of the projection. We need locally stable nodal and edge projections that commute with the gradient and preserve the prescribed homogeneous boundary conditions. The original FW projections~\cite{falk2014} satisfy the first two requirements. Simply setting the boundary edge degrees of freedom to zero breaks commutation near the boundary~\cite[Section~4]{henning2020}. Hiptmair and Pechstein~\cite{hiptmair2019} adapted the lowest-order FW projections to homogeneous conditions on part of the boundary. Chaumont-Frelet and Vohral\'ik (CFV) constructed local projections for $\Hcurl{}$ and $H^1$ that accommodate such boundary conditions~\cite{chaumontfrelet2024a,chaumontfrelet2025b}.

We now turn to the construction of local commuting projections in the framework of finite element exterior calculus~\cite{arnold2006}. Falk and Winther~\cite{falk2014} constructed a family of local commuting projections for the full de Rham complex and established their stability in the corresponding graph norms. Inspired by their work, Arnold and Guzm\'an~\cite{arnoldguzman2021} constructed locally $L^2$-bounded commuting projections under an additional assumption on the local right inverses of the codifferential. Subsequently, Ern, Guzmán, Potu, and Vohralík \cite{ernguzmanpotuvohralik2026} constructed locally \(L^2\)-stable commuting projections for the entire de Rham complex by solving local discrete problems on Alfeld splits. They further extended the construction to preserve homogeneous boundary conditions on part of the boundary. More recently, Ern, Guzm\'an, and Potu (EGP)~\cite{ernguzmanpotu2026} introduced boundary weight functions to construct local commuting projections that preserve discrete traces, including nonzero boundary data.

For the LOD method considered here for time-harmonic Maxwell equation, local stability in the graph norms suffices. With practical implementation in mind, we therefore seek an economical modification that retains the structure of the lowest-order FW projections. Following the boundary weight construction of EGP projection, we first redefine the boundary nodal functionals. By considering the difference between the modified and original nodal functionals, we derive a unified correction formula for the degrees of freedom on interior edges incident to boundary vertices. Only one local lifting problem needs to be solved per boundary vertex. For boundary edges, we explicitly construct piecewise quadratic weight functions on the original surface triangulation, thereby avoiding auxiliary mesh subdivisions and local surface solves. The modified projections commute with the gradient and preserve discrete traces. On each element $K$, both projections depend only on data in the one-layer patch $N(K)$.

Building on~\cite{verfurth2017}, we develop an LOD method for heterogeneous time-harmonic Maxwell equations with PEC, PMC, and impedance boundary conditions. For the impedance problem, the main difficulty lies in exploiting the $L^2$ regularity of the tangential trace provided by the energy norm. This difficulty arises in two aspects of the analysis. First, in the proof of exponential decay of the element correctors, applying a cutoff to the gradient component of the regular decomposition in the kernel introduces an additional boundary term. Estimating this term by the standard trace inequality leads to a deterioration of the decay rate as $\kappa H$ decreases. Second, in the error analysis, for sources $\bf\in\Hdiv{\Omega}$ with nonzero normal trace in $L^2(\Gamma)$, the same trace inequality yields only a half-order estimate for the boundary contribution.

To overcome these difficulties, we establish a local surface approximation estimate for the nodal projection, which allows us to control the boundary trace of the scalar potential by its surface gradient. With this key estimate, we prove exponential decay of the ideal element correctors under the usual resolution condition (\Cref{asp:resolution}), with a decay rate independent of $\kappa$ and $H$ (\Cref{thm:decay}). Moreover, even for sources with nonzero normal trace, we obtain a first-order error estimate in $H$ for the ideal multiscale solution in the impedance energy norm (\Cref{thm:ideal-approximation}). On each corrector patch, we construct the corresponding local projections subject to homogeneous tangential boundary conditions on the artificial boundary. The resulting local kernel need not be a subspace of the global kernel. Following~\cite{chen_preprint}, we establish the stability and error estimates for the localized LOD method by means of transfer operators. Under suitable oversampling conditions, we obtain first-order convergence in $H$ for both PEC and impedance boundary conditions (\Cref{cor:localized-error}). For PMC boundary conditions, the normal trace contributes an $O(H^{1/2})$ term to our error bound.

Finally, we consider preconditioning. Larger corrector patches increase the overlap of the basis functions and typically make the LOD matrix denser. To the best of our knowledge, the only previous study devoted to preconditioning the assembled LOD stiffness matrix is that of Brenner, Garay, and Sung~\cite{brenner2021lod} for coercive elliptic problems. For Maxwell problems, we assemble a second LOD matrix with fewer oversampling layers. We use its inverse as a left preconditioner. Appendix~\ref{app:gmres-preconditioning} gives a sufficient condition for uniform GMRES convergence in the energy inner product.

The remainder of this paper is organized as follows. \Cref{sec:setting} introduces the model problems and the modified FW projections. \Cref{sec:ideal-lod} presents the ideal LOD method and its analysis. \Cref{sec:localization} discusses localization, error estimates, and preconditioning. \Cref{sec:fully-discrete} discusses the error estimate for the fully discrete multiscale solution. \Cref{sec:numerics} presents the numerical experiments. \Cref{sec:conc} concludes the paper.

\section{Problem setting and discrete preliminaries}
\label{sec:setting}
\subsection{Continuous Maxwell problems}
Let $\Omega\subset\mathbb R^3$ be a bounded, contractible Lipschitz polyhedron with boundary $\Gamma$ and outward unit normal $\bn$. Boldface symbols denote vector fields and their function spaces. On $\omega\subseteq\Omega$, we denote the $L^2$ inner product and norm by $(\cdot,\cdot)_\omega$ and $\norm{\cdot}_\omega$. We omit the subscript when $\omega=\Omega$. The inner product is linear in its first argument. 

For $\bf\in\Hdiv{\Omega}$, we consider
\begin{equation*}
  \curl(\beps^{-1}\curl\bu)-\kappa^2\bmu\bu=\bf\qquad \text{in }\Omega
\end{equation*}
in the high-frequency regime $\kappa\ge\kappa_0\gg1$ \cite{chaumontfrelet2024b}. The coefficients $\beps^{-1},\bmu\in\bL^\infty(\Omega;\mathbb C^{3\times3})$ satisfy
\begin{equation*}
  \Real(\beps^{-1}\bxi\cdot\overline{\bxi})\ge c_{\beps}\abs{\bxi}^2,\qquad \Real(\bmu\bxi\cdot\overline{\bxi})\ge c_{\bmu}\abs{\bxi}^2
\end{equation*}
for all $\bxi\in\mathbb C^3$ and almost every $\bx\in\Omega$, with $c_{\beps},c_{\bmu}>0$. We impose one of the following boundary conditions on all of $\Gamma$.

\medskip
\noindent\textit{PEC boundary condition.} We impose a zero tangential trace and take
\begin{equation*}
  \bu\times\bn=\bzero\quad \text{on }\Gamma,\qquad \bV=\Hcurl[0]{\Omega}:=\{\bv\in\Hcurl{\Omega}:\bv\times\bn=\bzero\text{ on }\Gamma\}.
\end{equation*}

\noindent\textit{PMC boundary condition.} The natural boundary condition and the energy space are
\begin{equation*}
  (\beps^{-1}\curl\bu)\times\bn=\bzero\quad \text{on }\Gamma,\qquad \bV=\Hcurl{\Omega}.
\end{equation*}

\noindent\textit{Impedance boundary condition.} Let $\bv_t=\bn\times(\bv\times\bn)$ denote the tangential component of $\bv$. For fixed $\lambda>0$, we impose
\begin{equation*}
  (\beps^{-1}\curl\bu)\times\bn-\ii\kappa\lambda\bu_t=\bzero\quad \text{on }\Gamma.
\end{equation*}
The energy space is
\begin{equation*}
  \bV=\{\bv\in\Hcurl{\Omega}:\bv_t\in\bL^2_t(\Gamma)\},\qquad \bL^2_t(\Gamma)=\{\bg\in\bL^2(\Gamma):\bg\cdot\bn=0\}.
\end{equation*}

In all three cases we seek $\bu\in\bV$ such that
\begin{equation*}
  B(\bu,\bv)=(\bf,\bv)\qquad \text{for all }\bv\in\bV.
\end{equation*}
We define the sesquilinear form and the energy norm locally. For $\omega\subseteq\Omega$, let $\Gamma_\omega=\Gamma\cap\partial\omega$ and set
\begin{equation*}
  \widehat{B}_\omega(\bu,\bv)=(\beps^{-1}\curl\bu,\curl\bv)_\omega-\kappa^2(\bmu\bu,\bv)_\omega,\qquad \norm{\bv}_{\kappa,\omega}^2=\norm{\curl\bv}_\omega^2+\kappa^2\norm{\bv}_\omega^2.
\end{equation*}
For PEC or PMC boundary conditions, we take
\begin{equation*}
  B_\omega=\widehat{B}_\omega,\qquad \tnorm{\cdot}_\omega=\norm{\cdot}_{\kappa,\omega}.
\end{equation*}
For impedance boundary conditions, we add the boundary terms
\begin{equation*}
  B_\omega(\bu,\bv)=\widehat{B}_\omega(\bu,\bv)-\ii\kappa\lambda\duality{\bu_t}{\bv_t}_{\Gamma_\omega},\qquad \tnorm{\bv}_\omega^2=\norm{\bv}_{\kappa,\omega}^2+\kappa\lambda\norm{\bv_t}_{\Gamma_\omega}^2.
\end{equation*}
Here $\duality{\cdot}{\cdot}_{\Gamma_\omega}$ denotes the $L^2$ inner product on $\Gamma_\omega$. We write $B=B_\Omega$ and $\tnorm{\cdot}=\tnorm{\cdot}_\Omega$. The coefficient bounds give a constant $M_B>0$ independent of $\kappa$ and $H$ such that
\begin{equation*}
  \abs{B(\bu,\bv)}\le M_B\,\tnorm{\bu}\,\tnorm{\bv}\qquad \forall\,\bu,\bv\in\bV.
\end{equation*}

Throughout the paper, $A\lesssim B$ means that $A\leq CB$ for a positive constant $C$ independent of the mesh sizes and the wavenumber $\kappa$. The constant $C$ may vary from line to line. We write $A\simeq B$ if $A\lesssim B$ and $B\lesssim A$.

\begin{assumption}
For each wavenumber $\kappa$ under consideration, the Maxwell problem is well posed and
\begin{equation*}
  \inf_{\bu\in\bV\setminus\{\bzero\}} \sup_{\bv\in\bV\setminus\{\bzero\}} \frac{\abs{B(\bu, \bv)}}{\tnorm{\bu} \tnorm{\bv}}\gtrsim\gamma(\kappa)>0.
\end{equation*}
The stability scale $\gamma(\kappa)$ is independent of the mesh.
\end{assumption}

\begin{remark}
For PEC or PMC boundary conditions, the inf--sup constant can decrease near a resonance. For the constant-coefficient impedance problem, we have $\gamma(\kappa)\gtrsim\kappa^{-1}$ on $C^2$ domains that are star-shaped with respect to a ball \cite[Remark~3.5 and Proposition~3.6]{melenk2024}. For heterogeneous media on polyhedra, we keep the dependence on $\gamma(\kappa)$ explicit.
\end{remark}

\subsection{Meshes, patches, and finite element spaces}
Let $\cT_H$ be a conforming, shape-regular tetrahedral mesh of $\Omega$. Write $H_K=\operatorname{diam}K$ for $K\in\cT_H$ and $H=\max_{K\in\cT_H}H_K$.

Let $S_1(\cT_H)$ denote the space of continuous piecewise affine functions on $\cT_H$. The lowest-order \ned space of the first family is
\begin{equation*}
  \cN_0(\cT_H):=\{\bv\in\Hcurl{\Omega}: \bv|_T (\bx)=\ba_T\times\bx+\bb_T,\quad \ba_T, \bb_T\in\mathbb{C}^3, T\in\cT_H \}.
\end{equation*}
Set $\bV_H:=\cN_0(\cT_H)\cap\bV$. For each $T\in\mathcal T_H$, define the $\ell$-layer patch
$N^\ell(T)$ recursively by
\[
\begin{aligned}
N^0(T)&:=\operatorname{int}(T),\\
N^\ell(T)&:=\operatorname{int}\left(
\bigcup\left\{K\in\mathcal T_H:
K\cap\overline{N^{\ell-1}(T)}\neq\varnothing
\right\}\right),
\quad \ell\geq1.
\end{aligned}
\]
We write $N(T):=N^1(T)$. For fixed $j$, shape regularity gives $H_{K'}\simeq H_K$ whenever $K'\subset N^j(K)$.

\subsection{Trace-preserving Falk--Winther projections}
\label{sec:fw}
We modify the lowest-order FW projections \cite{falk2014} by coupling volume and boundary functionals as in \cite{ernguzmanpotu2026}. For homogeneous boundary conditions, see also \cite[Section~3.2]{hiptmair2019}. Appendix~\ref{app:fw} gives the construction of the nodal and edge projections
\begin{equation*}
  \QIV:H^1(\Omega)\to S_1(\cT_H),\qquad \QIE:\Hcurl{\Omega}\to\cN_0(\cT_H).
\end{equation*}

\begin{figure}[htbp]
    \centering
    \includegraphics[width=0.8\linewidth]{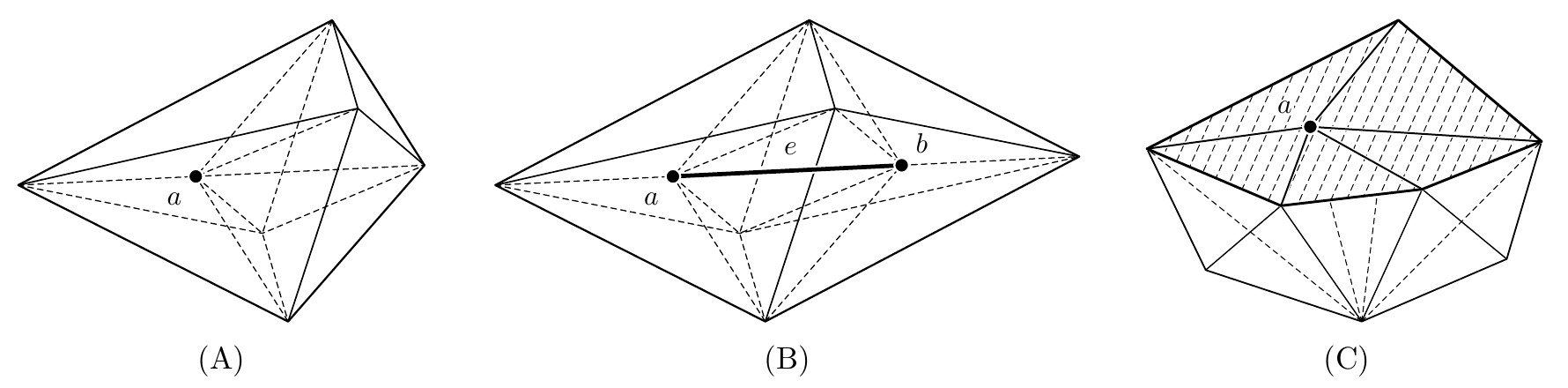}
    \label{fig:patches}
\end{figure}

Let $\omega_a$ be the star of a vertex $a$, see Figure~\ref{fig:patches}(A). For an edge $e=[a,b]$, set $U_e=\operatorname{int}(\overline{\omega_a}\cup\overline{\omega_b})$, see Figure~\ref{fig:patches}(B). We assume that $\omega_a$ and $U_e$ are Lipschitz domains with contractible closures. For a boundary vertex $a$, let $\omega_a^\Gamma$ be its star in the boundary triangulation. We assume that the triangles in each $\omega_a^\Gamma$ are edge-connected, see Figure~\ref{fig:patches}(C). For a boundary face $F$, let $\omega_F^\Gamma$ be the union of the three vertex stars of $F$ on $\Gamma$.

We prove the following three lemmas in Appendix~\ref{app:fw-proofs}. The constants in the estimates depend only on mesh shape regularity.

\begin{lemma}
\label{lem:fw-commute}
The maps $\QIV$ and $\QIE$ are projections onto $S_1(\cT_H)$ and $\cN_0(\cT_H)$, respectively. They satisfy
\begin{equation}
  \label{eq:fw-commute}
  \QIE\nabla p=\nabla\QIV p\qquad \forall p\in H^1(\Omega).
\end{equation}
\end{lemma}

\begin{lemma}
\label{lem:fw-stability}
For every $K\in\cT_H$, $p\in H^1(\Omega)$ and $\bv\in\Hcurl{\Omega}$,
\begin{gather}
  \label{eq:fw-node}
  H_K^{-1}\norm{p-\QIV p}_K+\norm{\nabla(p-\QIV p)}_K\lesssim\norm{\nabla p}_{N(K)}, \\*
  \label{eq:fw-edge}
  \norm{\QIE\bv}_K\lesssim\norm{\bv}_{N(K)}+H_K\norm{\curl\bv}_{N(K)},\qquad \norm{\curl\QIE\bv}_K\lesssim\norm{\curl\bv}_{N(K)}.
\end{gather}
\end{lemma}

\begin{lemma}
\label{lem:fw-trace}
Let $p\in H^1(\Omega)$ and $\bv\in\Hcurl{\Omega}$. If $p|_\Gamma=p_H|_\Gamma$ for some $p_H\in S_1(\cT_H)$, then $(\QIV p)|_\Gamma=p_H|_\Gamma$. If $\bv_t=(\bv_H)_t$ for some $\bv_H\in\cN_0(\cT_H)$, then $(\QIE\bv)_t=(\bv_H)_t$ on $\Gamma$.

On each boundary face $F$ of $K\in\cT_H$,
\begin{equation}
  \label{eq:fw-traces}
  \norm{\QIV p}_F\lesssim\norm{p}_{\omega_F^\Gamma},\qquad \norm{(\QIE\bv)_t}_F\lesssim\norm{\bv_t}_{\omega_F^\Gamma},
\end{equation}
where the second bound assumes $\bv_t\in\bL_t^2(\Gamma)$. If $p|_{\omega_F^\Gamma}\in H^1(\omega_F^\Gamma)$, then
\begin{equation}
  \label{eq:fw-surface}
  H_K^{-1}\norm{p-\QIV p}_F+\norm{\nabla_\Gamma(p-\QIV p)}_F\lesssim\norm{\nabla_\Gamma p}_{\omega_F^\Gamma}.
\end{equation}
\end{lemma}

Set $\Gamma_D=\Gamma$ for PEC boundary conditions and $\Gamma_D=\emptyset$ for PMC or impedance boundary conditions. In $H^1_D(\Omega)$ and $\bH^1_D(\Omega)$ the trace vanishes on $\Gamma_D$. In $\Hcurl[D]{\Omega}$ only the tangential trace must vanish there. Let $S_H=S_1(\cT_H)\cap H^1_D(\Omega)$. By \Cref{lem:fw-commute,lem:fw-trace}, $\QIV$ maps $H^1_D(\Omega)$ onto $S_H$ and $\QIE$ maps $\bV$ onto $\bV_H$.

\subsection{Regular decomposition in the kernel of \texorpdfstring{$\QIE$}{the edge projection}}
\begin{lemma}
\label{lem:decomp}
For every $\bv\in\bV$, there exist $\bz\in\bH_D^1(\Omega)$ and $\theta\in H_D^1(\Omega)$ such that $\bv-\QIE\bv=\bz^E+\nabla\theta^V$, where
\begin{equation*}
  \bz^E=(\bI-\QIE)\bz,\qquad \theta^V=(I-\QIV)\theta.
\end{equation*}
For $K\in\cT_H$ we have
\begin{equation*}
  H_K^{-1}\norm{\bz^E}_K+\norm{\curl\bz^E}_K\lesssim\norm{\curl\bv}_{N^3(K)},\qquad H_K^{-1}\norm{\theta^V}_K+\norm{\nabla\theta^V}_K\lesssim\norm{\bv}_{N^3(K)}.
\end{equation*}
\end{lemma}

\begin{proof}
The quasi-interpolant $\bI_H^S$ in \cite[Theorem~1]{schoberl2008} gives the decomposition $\bv-\bI_H^S\bv=\bz+\nabla\theta$ with the local bounds
\begin{equation*}
  H_K^{-1}\norm{\bz}_K+\norm{\nabla\bz}_K\lesssim\norm{\curl\bv}_{N^2(K)},\qquad H_K^{-1}\norm{\theta}_K+\norm{\nabla\theta}_K\lesssim\norm{\bv}_{N^2(K)}
\end{equation*}
on each element $K$. Applying $\bI-\QIE$ to this decomposition gives the asserted identity by $\QIE\bI_H^S=\bI_H^S$ and \eqref{eq:fw-commute}. To estimate $\bz^E$ and $\theta^V$, apply \eqref{eq:fw-edge} to $\bz$ and \eqref{eq:fw-node} to $\theta$. Summing the local bounds over $K'\subset N(K)$ gives the result since $N^2(K')\subseteq N^3(K)$ and $H_{K'}\simeq H_K$.
\end{proof}

\section{Ideal LOD method}
\label{sec:ideal-lod}
Let $\bW=\ker(\QIE|_{\bV})$. Since $\QIE$ is a projection onto $\bV_H$, we have $\bV=\bV_H\oplus\bW$. For a union of coarse elements $\omega\subseteq\Omega$, set
\begin{equation*}
  \bW(\omega):=\{\bw\in\bW: \bw=\bzero \text{ almost everywhere in } \Omega\setminus\omega\}.
\end{equation*}
For $\bv\in\bV$, we define the primal and adjoint ideal correctors $\IdC\bv,\aIdC\bv\in\bW$ by
\begin{equation*}
  B(\IdC\bv,\bw)=B(\bv,\bw),\qquad B(\bw,\aIdC\bv)=B(\bw,\bv)\qquad\forall\,\bw\in\bW.
\end{equation*}
If $\beps^{-1}$ and $\bmu$ are symmetric, then $B(\bu,\bv)=B(\overline{\bv},\overline{\bu})$. Since $\bW$ is closed under complex conjugation, we have
\begin{equation*}
  \aIdC\bv=\overline{\IdC\overline{\bv}}\qquad \forall\,\bv\in\bV.
\end{equation*}

\subsection{Stability of the fine-scale problems}
\label{sec:fine-sta}
For $\bw\in\bW$, \Cref{lem:decomp} gives $\bw=\bz_w^E+\nabla\theta_w^V$ with
\begin{equation*}
  \bz_w^E=(\bI-\QIE)\bz_w,\qquad \theta_w^V=(I-\QIV)\theta_w.
\end{equation*}
By \eqref{eq:fw-commute}, both components lie in $\bW$. Summing the estimates in \Cref{lem:decomp} gives
\begin{equation}
  \label{eq:dcp-esti}
  \norm{\bz_w^E}\lesssim H \norm{\curl \bw},\qquad H^{-1} \norm{\theta_w^V}+\norm{\nabla \theta_w^V}\lesssim\norm{\bw}.
\end{equation}
We next estimate the tangential trace of $\bz_w^E$ on a boundary face $F$ of $K$. We apply the trace inequality to $\bz_w$ and the inverse trace inequality to $\QIE\bz_w$. This gives
\begin{equation}
  \label{eq:trace-esti}
  \norm{(\bz_w^E)_t}_F^2\lesssim H_K^{-1}\norm{\bz_w}_K^2+H_K\norm{\nabla\bz_w}_K^2+H_K^{-1}\norm{\QIE\bz_w}_K^2\lesssim H_K\norm{\curl\bw}_{N^3(K)}^2.
\end{equation}
The last step follows from \eqref{eq:fw-edge} and the bounds on $\bz_w$ in the proof of \Cref{lem:decomp}. Summing over the boundary faces gives $\norm{(\bz_w^E)_t}_\Gamma^2\lesssim H\norm{\curl\bw}^2$.

For impedance boundary conditions, $\bw_t\in\bL^2_t(\Gamma)$. The weak surface gradient $\nabla_\Gamma\theta_w^V=\bw_t-(\bz_w^E)_t$ is therefore square integrable, so $\theta_w^V|_\Gamma\in H^1(\Gamma)$. Since $\QIV\theta_w^V=0$, the surface estimate \eqref{eq:fw-surface} gives
\begin{equation}
  \label{eq:potential-trace}
  H_K^{-1}\norm{\theta_w^V}_F\lesssim\norm{\nabla_\Gamma\theta_w^V}_{\omega_F^\Gamma}\lesssim\norm{\bw_t}_{\omega_F^\Gamma}+H_K^{1/2}\norm{\curl\bw}_{N^4(K)}.
\end{equation}
For the second inequality, we applied \eqref{eq:trace-esti} on the faces of $\omega_F^\Gamma$. Each such face belongs to an element in $N(K)$.

We take as test function
\begin{equation*}
  \SF(\bw):=\bz_w^E-\nabla\theta_w^V=2\bz_w^E-\bw\in\bW.
\end{equation*}
Let $M_{\beps}=\norm{\beps^{-1}}_{L^\infty(\Omega)}$ and $M_{\bmu}=\norm{\bmu}_{L^\infty(\Omega)}$. For PEC or PMC boundary conditions, set $\tau=0$. For impedance boundary conditions, we use the imaginary part of $B$ to control the boundary term. Choose $\tau$ such that
\begin{equation}
  \label{eq:tau}
  0<\tau\le\frac12 \min \{1, \frac{c_{\beps}}{M_{\beps}}, \frac{c_{\bmu}}{M_{\bmu}} \}.
\end{equation}
Set
\begin{equation*}
  \bigl(\sigma(\bw),\rho_H\bigr)=
  \begin{cases}
    (\kappa^2\norm{\bz_w^E}^2,\,\kappa^2H^2) &\text{for PEC or PMC boundary conditions}, \\
    (\kappa^2\norm{\bz_w^E}^2+\kappa\lambda\norm{(\bz_w^E)_t}_\Gamma^2,\,\kappa^2H^2+\kappa\lambda H) &\text{for impedance boundary conditions}.
  \end{cases}
\end{equation*}
By \eqref{eq:dcp-esti} and \eqref{eq:trace-esti}, $\sigma(\bw)\le C_d\rho_H\norm{\curl\bw}^2$. We choose $C_d$ so that the same bound holds on all corrector patches. The constants may depend on the coefficient bounds and the fixed impedance. They are independent of $H$ and $\kappa$.

\begin{lemma}
\label{lem:garding}
There exist constants $c_G, C_G > 0$, independent of $H$ and $\kappa$, such that for every $\bw \in \bW$,
\begin{equation*}
  (\Real+\tau \Imag) B(\bw, \SF(\bw))+C_G \sigma(\bw)\ge c_G \tnorm{\bw}^2,\qquad (\Real+\tau \Imag) B(\SF(\bw),\bw)+C_G \sigma(\bw)\ge c_G \tnorm{\bw}^2.
\end{equation*}
\end{lemma}
\begin{proof}
We first consider the impedance problem. Write $\bz=\bz_w^E$. Since $\SF(\bw)=2\bz-\bw$ and $\curl\SF(\bw)=\curl\bw$,
\begin{equation*}
  B(\bw,\SF(\bw))=(\beps^{-1}\curl\bw,\curl\bw)+\kappa^2(\bmu\bw,\bw)+\ii\kappa\lambda\norm{\bw_t}_\Gamma^2-2\kappa^2(\bmu\bw,\bz)-2\ii\kappa\lambda\duality{\bw_t}{\bz_t}_\Gamma.
\end{equation*}
For $(A,c)=(\beps^{-1},c_{\beps})$ or $(\bmu,c_{\bmu})$, \eqref{eq:tau} gives
\begin{equation*}
  (\Real+\tau\Imag)(A\bq,\bq)\ge(c-\tau\norm{A}_{L^\infty(\Omega)})\norm{\bq}^2\ge\tfrac12 c\norm{\bq}^2\qquad\forall\,\bq\in\bL^2(\Omega).
\end{equation*}
The boundary term gives $\tau\kappa\lambda\norm{\bw_t}_\Gamma^2$. For the cross terms, we apply $\abs{(\Real+\tau\Imag)z}\le\sqrt{1+\tau^2}\abs{z}$ and Young's inequality to obtain
\begin{align*}
  2\kappa^2\sqrt{1+\tau^2}\abs{(\bmu\bw,\bz)} &\le\tfrac{c_{\bmu}}4\kappa^2\norm{\bw}^2+\tfrac{4(1+\tau^2)M_{\bmu}^2}{c_{\bmu}}\kappa^2\norm{\bz}^2, \\
  2\kappa\lambda\sqrt{1+\tau^2}\abs{\duality{\bw_t}{\bz_t}_\Gamma} &\le\tfrac{\tau}2\kappa\lambda\norm{\bw_t}_\Gamma^2+\tfrac{2(1+\tau^2)}{\tau}\kappa\lambda\norm{\bz_t}_\Gamma^2.
\end{align*}
Combining the bounds proves the first inequality with
\begin{equation*}
  c_G=\min\{c_{\beps}/2,c_{\bmu}/4,\tau/2\},\qquad C_G=\max\{4(1+\tau^2)M_{\bmu}^2/c_{\bmu},2(1+\tau^2)/\tau\}.
\end{equation*}
For PEC or PMC boundary conditions, we omit the boundary terms and set $\tau=0$ in the volume estimates. We can then take $c_G=\min\{c_{\beps}/2,c_{\bmu}/4\}$ and $C_G=4M_{\bmu}^2/c_{\bmu}$. Interchanging the arguments of $B$ leaves the diagonal terms unchanged. The same bounds apply to the cross terms in the reverse order.
\end{proof}

\begin{assumption}
\label{asp:resolution}
The coarse mesh satisfies $C_G C_d \rho_H \le c_G / 2$.
\end{assumption}

\begin{theorem}
\label{thm:ideal-infsup}
Under \Cref{asp:resolution}, there is a constant $\alpha_{\bW}>0$, independent of $H$ and $\kappa$, such that
\begin{equation*}
  \inf_{\bw\in\bW\setminus\{\bzero\}} \sup_{\bphi\in\bW\setminus\{\bzero\}} \frac{\abs{B(\bw, \bphi)}}{\tnorm{\bw} \tnorm{\bphi}}\ge\alpha_{\bW},\qquad \inf_{\bw\in\bW\setminus\{\bzero\}} \sup_{\bphi\in\bW\setminus\{\bzero\}} \frac{\abs{B(\bphi, \bw)}}{\tnorm{\bphi} \tnorm{\bw}}\ge\alpha_{\bW}.
\end{equation*}
Both ideal corrector problems are well posed. The primal and adjoint corrector operators are bounded uniformly in $H$ and $\kappa$.
\end{theorem}
\begin{proof}
Let $\bw \in \bW$. \Cref{lem:garding}, the estimate $\sigma(\bw) \le C_d \rho_H \tnorm{\bw}^2$, and \Cref{asp:resolution} give
\begin{equation*}
  (\Real+\tau \Imag) B(\bw, \SF(\bw))\ge(c_G-C_G C_d \rho_H) \tnorm{\bw}^2\ge\frac{c_G}{2}\tnorm{\bw}^2.
\end{equation*}
We have $\SF(\bw)=2\bz_w^E-\bw$ and $\curl\SF(\bw)=\curl\bw$. The bound on $\sigma(\bw)$ thus gives $\tnorm{\SF(\bw)}\le C_{\SF}\tnorm{\bw}$ uniformly in $H$ and $\kappa$. Hence for $\bw\ne\bzero$,
\begin{equation*}
  \sup_{\bphi\in\bW\setminus\{\bzero\}} \frac{\abs{B(\bw, \bphi)}}{\tnorm{\bphi}}\ge\frac{\abs{B(\bw, \SF(\bw))}}{\tnorm{\SF(\bw)}}\ge\frac{(\Real+\tau \Imag) B(\bw, \SF(\bw))}{\sqrt{1+\tau^2} \tnorm{\SF(\bw)}}\ge\frac{c_G}{2\sqrt{1+\tau^2} C_{\SF}} \tnorm{\bw}.
\end{equation*}
With $\alpha_{\bW}:=c_G/(2\sqrt{1+\tau^2}C_{\SF})$, the second inequality in \Cref{lem:garding} similarly gives
\begin{equation*}
  \sup_{\bphi\in\bW\setminus\{\bzero\}} \frac{\abs{B(\bphi, \bw)}}{\tnorm{\bphi}}\ge\alpha_{\bW} \tnorm{\bw}.
\end{equation*}
Since $\bW$ is closed in $\bV$, the two inf--sup bounds and continuity of $B$ imply well-posedness. They also give the uniform bounds on both correctors.
\end{proof}

\begin{remark}
\label{rem:localized-test}
For a union $S$ of coarse elements, let $N^j(S)$ be the interior of the union of their closed $j$-layer patches. If $\bw\in\bW(S)$, the test function $\bphi=\SF(\bw)$ satisfies
\begin{equation}
  \label{eq:localized-test}
  \bphi\in\bW(N^3(S)),\qquad \tnorm{\bphi}\lesssim\tnorm{\bw},\qquad \tnorm{\bw}^2\lesssim\min\{\abs{B(\bw,\bphi)},\abs{B(\bphi,\bw)}\}.
\end{equation}
Indeed, if $K$ lies outside $N^3(S)$, then $\bw$ vanishes on $N^3(K)$. By \Cref{lem:decomp}, $\bz_w^E$ vanishes on $K$, and so does $\bphi=2\bz_w^E-\bw$. The two bounds follow from the proof of \Cref{thm:ideal-infsup}.
\end{remark}

\subsection{Ideal multiscale spaces and approximation}
Set $\Ims{\bV}:=(\bI-\IdC)\bV_H$ and $\aIms{\bV}:=(\bI-\aIdC)\bV_H$. The corrector equations give $B(\Ims{\bV},\bW)=0$ and $B(\bW,\aIms{\bV})=0$. Both correctors act as the identity on $\bW$. Hence $\Ims{\bV}=(\bI-\IdC)\bV$ and $\aIms{\bV}=(\bI-\aIdC)\bV$. In particular,
\begin{equation*}
  \bV=\Ims{\bV}\oplus\bW=\aIms{\bV}\oplus\bW.
\end{equation*}
The ideal method seeks $\Ims{\bu} \in \Ims{\bV}$ such that
\begin{equation}
  \label{eq:ideal-lod}
  B(\Ims{\bu}, \aIms{\bv})=(\bf, \aIms{\bv})\quad \forall \aIms{\bv}\in\aIms{\bV}.
\end{equation}

\begin{lemma}
\label{lem:ms-infsup}
Under \Cref{asp:resolution}, the ideal LOD problem~\eqref{eq:ideal-lod} has a unique solution and satisfies the inf--sup condition
\begin{equation*}
  \inf_{\Ims{\bu}\in\Ims{\bV}\setminus\{\bzero\}} \sup_{\aIms{\bv}\in\aIms{\bV}\setminus\{\bzero\}} \frac{\abs{B(\Ims{\bu},\aIms{\bv})}}{\tnorm{\Ims{\bu}}\tnorm{\aIms{\bv}}}\gtrsim\gamma(\kappa).
\end{equation*}
\end{lemma}

\begin{proof}
Fix $\Ims{\bu}\in\Ims{\bV}$. For $\bv\in\bV$, set $\aIms{\bv}=(\bI-\aIdC)\bv$. Since $\aIdC\bv\in\bW$, we have $B(\Ims{\bu},\aIms{\bv})=B(\Ims{\bu},\bv)$. Moreover, \Cref{thm:ideal-infsup} gives
\begin{equation*}
  \tnorm{\aIms{\bv}}\le\left(1+\frac{M_B}{\alpha_{\bW}}\right) \tnorm{\bv}.
\end{equation*}
The continuous inf--sup condition now gives
\begin{equation*}
  \sup_{\aIms{\bv}\in\aIms{\bV}\setminus\{\bzero\}} \frac{\abs{B(\Ims{\bu},\aIms{\bv})}}{\tnorm{\aIms{\bv}}}\ge\tfrac{1}{1+M_B / \alpha_{\bW}} \sup_{\bv\in\bV\setminus\{\bzero\}} \frac{\abs{B(\Ims{\bu},\bv)}}{\tnorm{\bv}}\gtrsim\tfrac{\gamma(\kappa)}{1+M_B / \alpha_{\bW}} \tnorm{\Ims{\bu}}.
\end{equation*}
The trial and test spaces have the same finite dimension, so the inf--sup bound implies unique solvability.
\end{proof}

\begin{corollary}
\label{cor:ideal-stability}
Under \Cref{asp:resolution}, the ideal LOD solution $\Ims{\bu}$ defined by~\eqref{eq:ideal-lod} satisfies
\begin{equation*}
  \tnorm{\Ims{\bu}}\lesssim C_{\rm st}(\kappa) \norm{\bf},
\end{equation*}
with $C_{\rm st}(\kappa) := \big(\kappa\gamma(\kappa)\big)^{-1}$.
\end{corollary}
\begin{proof}
The stability bound follows from \Cref{lem:ms-infsup} and the estimate
\begin{equation*}
  \abs{(\bf,\aIms{\bv})}\le\norm{\bf}\norm{\aIms{\bv}}\le\kappa^{-1}\norm{\bf}\tnorm{\aIms{\bv}}. \qedhere
\end{equation*}
\end{proof}

We write the boundary contribution to the error bound as
\begin{equation}
  \label{eq:source-boundary}
  \mathcal B_H(\bf)=
  \begin{cases}
    0 & \text{for PEC boundary conditions}, \\
    H^{1/2}\kappa^{-1}\norm{\bf\cdot\bn}_\Gamma & \text{for PMC boundary conditions}, \\
    H(\kappa\lambda)^{-1/2}\norm{\bf\cdot\bn}_\Gamma & \text{for impedance boundary conditions}.
  \end{cases}
\end{equation}

\begin{theorem}
\label{thm:ideal-approximation}
Suppose that \Cref{asp:resolution} holds and $\bf\in\Hdiv{\Omega}$. For PMC and impedance boundary conditions assume also that $\bf\cdot\bn\in L^2(\Gamma)$. Then
\begin{equation*}
  \tnorm{\bu-\Ims{\bu}}\lesssim H\norm{\bf}_{\Hdiv{\Omega}}+\mathcal B_H(\bf).
\end{equation*}
\end{theorem}
\begin{proof}
Since $\bu-\QIE\bu\in\bW$, we have $(\bI-\IdC)\bu=(\bI-\IdC)\QIE\bu\in\Ims{\bV}$. This function solves \eqref{eq:ideal-lod} because $B(\bW,\aIms{\bV})=0$. Hence $\Ims{\bu}=(\bI-\IdC)\bu$ as in \cite[Lemma~6]{gallistl2018}. The error $\bu-\Ims{\bu}=\IdC\bu\in\bW$ satisfies
\begin{equation*}
  B(\bu-\Ims{\bu},\bw)=(\bf,\bw)\qquad \forall\,\bw\in\bW.
\end{equation*}
By \Cref{thm:ideal-infsup},
\begin{equation*}
  \tnorm{\bu-\Ims{\bu}}\le\frac{1}{\alpha_{\bW}} \sup_{\bw\in\bW\setminus\{\bzero\}} \frac{\abs{(\bf,\bw)}}{\tnorm{\bw}}.
\end{equation*}

For $\bw\in\bW$, write $\bw=\bz_w^E+\nabla\theta_w^V$ as in \Cref{lem:decomp}. Integration by parts gives
\begin{equation*}
  (\bf,\bw)=(\bf,\bz_w^E)-(\divv\bf,\theta_w^V)+\duality{\bf\cdot\bn}{\theta_w^V}_\Gamma.
\end{equation*}
By \eqref{eq:dcp-esti}, both volume terms are $O\!\left(H\norm{\bf}_{\Hdiv{\Omega}}\tnorm{\bw}\right)$.

\smallskip
\noindent\textit{PEC boundary condition.} Since $\theta_w^V\in H_0^1(\Omega)$, the boundary term vanishes.

\smallskip
\noindent\textit{PMC boundary condition.} On each boundary face $F$ of $K$, the trace inequality and \Cref{lem:decomp} give
\begin{equation*}
  \norm{\theta_w^V}_F\lesssim H_K^{-1/2}\norm{\theta_w^V}_K+H_K^{1/2}\norm{\nabla\theta_w^V}_K\lesssim H_K^{1/2}\norm{\bw}_{N^3(K)}.
\end{equation*}
Summing the squared bounds over the boundary faces yields
\begin{equation*}
  \norm{\theta_w^V}_\Gamma\lesssim H^{1/2}\norm{\bw}\le H^{1/2}\kappa^{-1}\tnorm{\bw}.
\end{equation*}

\smallskip
\noindent\textit{Impedance boundary condition.} We square \eqref{eq:potential-trace} and sum over the boundary faces. Bounded overlap and $\kappa\lambda H\lesssim1$ from \Cref{asp:resolution} give
\begin{equation*}
  \norm{\theta_w^V}_\Gamma\lesssim H\bigl(\norm{\bw_t}_\Gamma+H^{1/2}\norm{\curl\bw}\bigr)\lesssim H(\kappa\lambda)^{-1/2}\tnorm{\bw}.
\end{equation*}

\smallskip
Combining the boundary and volume estimates with \eqref{eq:source-boundary} gives
\begin{equation}
  \label{eq:loadkernel}
  |(\bf,\bw)|\lesssim\bigl(H\norm{\bf}_{\Hdiv{\Omega}}+\mathcal B_H(\bf)\bigr)\tnorm{\bw}.
\end{equation}
The result follows by taking the supremum over $\bw\in\bW$ with $\tnorm{\bw}=1$.
\end{proof}

\subsection{Exponential decay of element correctors}
\label{sec:exp-decay}
Let $B_T$ denote the restriction of $B$ to $T\in\cT_H$. For impedance boundary conditions, it includes the integral over $\partial T\cap\Gamma$. Given $\bv_H\in\bV_H$, the ideal element correctors $\IdEC\bv_H,\aIdEC\bv_H\in\bW$ satisfy, for all $\bw\in\bW$,
\begin{align}
  \label{eq:pri-ideal-corr}
  B(\IdEC\bv_H,\bw)&=B_T(\bv_H,\bw), \\
  \label{eq:adj-ideal-corr}
  B(\bw,\aIdEC\bv_H)&=B_T(\bw,\bv_H).
\end{align}
By \Cref{thm:ideal-infsup}, both problems are well posed. Summing \eqref{eq:pri-ideal-corr} and \eqref{eq:adj-ideal-corr} over $T\in\cT_H$ gives the two global corrector equations. By uniqueness,
\begin{equation*}
  \IdC\bv_H=\sum_{T\in\cT_H}\IdEC\bv_H,\qquad \aIdC\bv_H=\sum_{T\in\cT_H}\aIdEC\bv_H.
\end{equation*}
Continuity of $B_T$ gives
\begin{equation}
  \label{eq:el-cor-esti}
  \tnorm{\IdEC\bv_H}+\tnorm{\aIdEC\bv_H}\lesssim\tnorm{\bv_H}_T.
\end{equation}

Under \Cref{asp:resolution}, \eqref{eq:fw-edge} controls the volume terms in the energy norm. For impedance boundary conditions, \eqref{eq:fw-traces} controls the boundary term. Thus
\begin{equation}
  \label{eq:fw-energy}
  \tnorm{\QIE\bv}_K\lesssim\tnorm{\bv}_{N(K)}\qquad \forall\bv\in\bV.
\end{equation}
We take $s=6$ throughout the cutoff and decay arguments.

\begin{lemma}
\label{lem:cutoff}
Let $\bw\in\bW$ and let $\chi$ be continuous and piecewise affine on $\cT_H$ with $0\le\chi\le1$. Under \Cref{asp:resolution} there are $\bw_\chi,\bw_{1-\chi}\in\bW$ such that $\bw=\bw_\chi+\bw_{1-\chi}$ and
\begin{equation}
  \label{eq:decay-cutoff}
  \tnorm{\bw_\chi}_K+\tnorm{\bw_{1-\chi}}_K\lesssim\tnorm{\bw}_{N^s(K)}.
\end{equation}
If $\chi$ is constant on $N^s(K)$, then $\bw_\chi=\chi\bw$ on $K$.
\end{lemma}
\begin{proof}
Multiplication of $\bw$ by $\chi$ introduces the term $\nabla\chi\times\bw$ in the curl. To keep only $\bz_w^E$ in this cross product, we set
\begin{equation*}
  \bv_\chi=\chi\bz_w^E+\nabla(\chi\theta_w^V)=\chi\bw+\theta_w^V\nabla\chi,\qquad \bw_\chi=(\bI-\QIE)\bv_\chi.
\end{equation*}
Use the same decomposition of $\bw$ for $1-\chi$. Then
\begin{equation*}
  \bw_\chi+\bw_{1-\chi}=(\bI-\QIE)(\bv_\chi+\bv_{1-\chi})=(\bI-\QIE)\bw=\bw.
\end{equation*}
On each $K\in\cT_H$,
\begin{equation*}
  \curl\bv_\chi=\chi\curl\bw+\nabla\chi\times\bz_w^E,\qquad \norm{\nabla\chi}_{L^\infty(K)}\lesssim H_K^{-1}.
\end{equation*}
Thus, by \Cref{lem:decomp},
\begin{equation*}
  \norm{\bv_\chi}_{\kappa,K}\lesssim\norm{\bw}_{\kappa,K}+H_K^{-1}\bigl(\norm{\bz_w^E}_K+\kappa\norm{\theta_w^V}_K\bigr)\lesssim\norm{\bw}_{\kappa,N^3(K)}.
\end{equation*}
For PEC boundary conditions, $\theta_w^V=0$ on $\Gamma$, so $(\bv_\chi)_t=\chi\bw_t=\bzero$ there.

For impedance boundary conditions, take a boundary face $F$ of $K$. On $F$ we have $(\bv_\chi)_t=\chi\bw_t+\theta_w^V\nabla_\Gamma\chi$. The factor $H_K$ in \eqref{eq:potential-trace} cancels the factor $H_K^{-1}$ from the cutoff. Hence
\begin{equation*}
  \kappa\lambda\norm{(\bv_\chi)_t}_F^2\lesssim\kappa\lambda\norm{\bw_t}_F^2+\kappa\lambda H_K^{-2}\norm{\theta_w^V}_F^2\lesssim\kappa\lambda\norm{\bw_t}_{\omega_F^\Gamma}^2+\kappa\lambda H_K\norm{\curl\bw}_{N^4(K)}^2.
\end{equation*}
Since $\kappa\lambda H_K\lesssim1$ by \Cref{asp:resolution}, we obtain $\tnorm{\bv_\chi}_K\lesssim\tnorm{\bw}_{N^4(K)}$. Applying \eqref{eq:fw-energy} to both cutoffs proves \eqref{eq:decay-cutoff}. If $\chi$ is constant on $N^s(K)$, then $\bv_\chi=\chi\bw$ there. Locality of $\QIE$ and $\QIE\bw=0$ give $\bw_\chi=\chi\bw$ on $K$.
\end{proof}

\begin{theorem}
\label{thm:decay}
Under \Cref{asp:resolution}, there exists $\beta_{0}\in(0,1)$ independent of $\kappa$ and $H$. For every $T\in\cT_H$ and every integer $j\ge0$,
\begin{equation*}
  \tnorm{\IdEC\bv_H}_{\Omega\setminus N^j(T)}+\tnorm{\aIdEC\bv_H}_{\Omega\setminus N^j(T)}\lesssim\beta_{0}^j\tnorm{\bv_H}_T\qquad \forall\bv_H\in\bV_H.
\end{equation*}
\end{theorem}
\begin{proof}
Fix $T$ and write $\bq=\IdEC\bv_H$ and $N^j=N^j(T)$. For $m\ge3s$, choose a cutoff function $\chi\in S_1(\cT_H)$ with $0\le\chi\le1$ such that
\begin{equation*}
  \chi=0\quad \text{in }N^m,\qquad \chi=1\quad \text{in }\Omega\setminus N^{m+1}.
\end{equation*}
By \Cref{lem:cutoff}, $\bq_\chi$ vanishes on $N^{m-s}$ and $\bq_{1-\chi}$ vanishes outside $N^{m+1+s}$. By \eqref{eq:localized-test}, $\bphi=\SF(\bq_\chi)$ vanishes on $N^{m-2s}$ and hence on $T$. It follows from \eqref{eq:pri-ideal-corr} that $B(\bq,\bphi)=0$. The supports of $\bq_{1-\chi}$ and $\bphi$ overlap only in $A=N^{m+1+s}\setminus N^{m-2s}$, so
\begin{equation*}
  \tnorm{\bq_\chi}^2\lesssim |B(\bq_{1-\chi},\bphi)|\lesssim\tnorm{\bq_{1-\chi}}_A\tnorm{\bq_\chi}.
\end{equation*}
We sum \eqref{eq:decay-cutoff} over $A$. The $s$-layer patches have bounded overlap and $N^s(A)\subseteq N^{m+1+2s}\setminus N^{m-3s}$. Since $\bq_\chi=\bq$ outside $N^{m+1+2s}$, we obtain
\begin{equation*}
  \tnorm{\bq}_{\Omega\setminus N^{m+1+2s}}^2\le\tnorm{\bq_\chi}^2\le C\tnorm{\bq}_{N^{m+1+2s}\setminus N^{m-3s}}^2=C\bigl(\tnorm{\bq}_{\Omega\setminus N^{m-3s}}^2-\tnorm{\bq}_{\Omega\setminus N^{m+1+2s}}^2\bigr).
\end{equation*}
Setting $m=j+3s$ and rearranging gives
\begin{equation*}
  \tnorm{\bq}_{\Omega\setminus N^{j+5s+1}}^2\le\frac{C}{1+C}\,\tnorm{\bq}_{\Omega\setminus N^j}^2\qquad \forall j\ge0.
\end{equation*}
Iterating this inequality and using \eqref{eq:el-cor-esti}, we obtain
\begin{equation*}
  \tnorm{\bq}_{\Omega\setminus N^j}\lesssim\beta_{0}^j\tnorm{\bv_H}_T,\qquad \beta_{0}=\left(\frac{C}{1+C}\right)^{1/(2(5s+1))}.
\end{equation*}
Interchanging the arguments of $B$ gives the adjoint estimate.
\end{proof}

\section{Localized LOD method}
\label{sec:localization}
\subsection{Localized correctors}
\label{sec:local-correctors}
For $T\in\cT_H$ and an integer $\ell\ge0$, let $\omega=\omega_{T,\ell}:=N^\ell(T)$ and set
\begin{equation*}
  \bV(\omega):=\{\bv\in\bV:\bv=\bzero\text{ almost everywhere in }\Omega\setminus\omega\}.
\end{equation*}
A boundary face of $\omega$ is physical if it lies in $\Gamma$ and artificial otherwise. Let $\Gamma_{\rm art}^\omega$ be the relative interior in $\partial\omega$ of the union of the closed artificial faces. We impose a zero tangential trace on
\begin{equation*}
  \Gamma_D^\omega:=
  \begin{cases}
    \partial\omega & \text{for PEC boundary conditions}, \\
    \Gamma_{\rm art}^\omega & \text{for PMC or impedance boundary conditions}.
  \end{cases}
\end{equation*}
We identify patch fields with their extensions by zero to $\Omega$.

\begin{assumption}
\label{asp:patch}
Each patch $\omega$ is a Lipschitz polyhedron whose mesh satisfies the geometric assumptions in \Cref{sec:fw}. The Dirichlet faces in each surface vertex star, if any, are edge-connected.
\end{assumption}

At each interface vertex, the Dirichlet faces form a single block in the cyclic order of the incident faces. Thus the interface is locally a polygonal arc. In the mixed case, $\Gamma_D^\omega$ and $\partial\omega\setminus\overline{\Gamma_D^\omega}$ give an admissible boundary partition in the sense of \cite[Definition~1]{pauly2018}.

We construct $\Pi_H^{V,\omega}$ and $\boldsymbol\Pi_H^{E,\omega}$ as in Appendix~\ref{app:fw}. At each vertex $a\in\overline{\Gamma_D^\omega}$ we choose an incident Dirichlet face $F_a$. For each edge $e$ of a Dirichlet face, \Cref{asp:patch} allows us to choose both triangle chains in Appendix~\ref{app:fw-boundary} within $\overline{\Gamma_D^\omega}$. Thus
\begin{equation*}
  F_a\subseteq\overline{\Gamma_D^\omega},\qquad \supp\boldsymbol\zeta_e\subseteq\overline{\Gamma_D^\omega}.
\end{equation*}
The corresponding functionals vanish on smooth functions supported away from $\Gamma_D^\omega$. By continuity and density \cite[pp.~1--2]{pauly2018},
\begin{equation*}
  p|_{\Gamma_D^\omega}=0\ \Longrightarrow\ (\Pi_H^{V,\omega}p)|_{\Gamma_D^\omega}=0,\qquad \bv_t|_{\Gamma_D^\omega}=\bzero\ \Longrightarrow\ (\boldsymbol\Pi_H^{E,\omega}\bv)_t|_{\Gamma_D^\omega}=\bzero.
\end{equation*}
The projections satisfy the commuting identity and local bounds in \Cref{lem:fw-commute,lem:fw-stability} uniformly on the patches.

We retain the global functionals on unchanged stars. If $N^2(K)\subseteq\omega$ and the stars used on $K$ avoid the artificial boundary, then
\begin{equation}
  \label{eq:patch-agreement}
  (\boldsymbol\Pi_H^{E,\omega}(\bv|_\omega))|_K=(\QIE\bv)|_K\qquad \forall\,\bv\in\Hcurl{\Omega}.
\end{equation}
The local kernel
\begin{equation*}
  \bW_{\rm loc}(\omega):=\{\bw\in\bV(\omega):\boldsymbol\Pi_H^{E,\omega}(\bw|_\omega)=\bzero\}
\end{equation*}
need not be a subspace of $\bW$.

\begin{lemma}
\label{lem:patch-infsup}
Under \Cref{asp:resolution,asp:patch}, the two inf--sup bounds in \Cref{thm:ideal-infsup} hold on the local kernel $\bW_{\rm loc}(\omega_{T,\ell})$. The lower bound is independent of $T$, $\ell$, $H$ and $\kappa$.
\end{lemma}
\begin{proof}
By \cite[Theorem~1]{schoberl2008} and mesh shape regularity, the proof of \Cref{lem:decomp} applies uniformly on $\omega$ with Dirichlet part $\Gamma_D^\omega$. For $\bw\in\bW_{\rm loc}(\omega)$, both terms in $\bw=\bz_w^E+\nabla\theta_w^V$ lie in the local kernel by commutativity. For impedance boundary conditions we need \eqref{eq:trace-esti} only on physical faces. Thus the same constant $C_d$ applies, and testing with $2\bz_w^E-\bw$ gives both bounds as in \Cref{thm:ideal-infsup}.
\end{proof}

For $\bv_H\in\bV_H$, find $\LC\bv_H,\aLC\bv_H\in\bW_{\rm loc}(\omega_{T,\ell})$ such that for all $\bw\in\bW_{\rm loc}(\omega_{T,\ell})$,
\begin{align}
  \label{eq:pri-loc}
  B_{\omega_{T,\ell}}(\LC\bv_H,\bw)&=B_T(\bv_H,\bw), \\
  \label{eq:adj-loc}
  B_{\omega_{T,\ell}}(\bw,\aLC\bv_H)&=B_T(\bw,\bv_H).
\end{align}
Set $\cC_\ell:=\sum_{T\in\cT_H}\LC$ and $\cC_\ell^\star:=\sum_{T\in\cT_H}\aLC$.

\begin{theorem}
\label{thm:localization}
Under \Cref{asp:resolution,asp:patch}, for every $\bv_H\in\bV_H$,
\begin{equation*}
  \tnorm{(\IdEC-\LC)\bv_H}+\tnorm{(\aIdEC-\aLC)\bv_H}\lesssim\beta_{0}^\ell\tnorm{\bv_H}_T,
\end{equation*}
where $\beta_{0}$ is given by \Cref{thm:decay}.
\end{theorem}
\begin{proof}
Write $\bq=\IdEC\bv_H$, $\bq_\ell=\LC\bv_H$ and $\omega=N^\ell(T)$. For $\bw_\ell,\bphi_\ell\in\bW_{\rm loc}(\omega)$, \eqref{eq:pri-loc} gives
\begin{equation*}
  B(\bw_\ell-\bq_\ell,\bphi_\ell)=B(\bw_\ell-\bq,\bphi_\ell)+B(\bq,\bphi_\ell)-B_T(\bv_H,\bphi_\ell).
\end{equation*}
Applying \Cref{lem:patch-infsup} to $\bw_\ell-\bq_\ell$ and using the triangle inequality, we obtain
\begin{equation*}
  \tnorm{\bq-\bq_\ell}\lesssim\inf_{\bw_\ell\in\bW_{\rm loc}(\omega)}\tnorm{\bq-\bw_\ell}+\sup_{\bphi_\ell\in\bW_{\rm loc}(\omega)\setminus\{\bzero\}} \frac{\abs{B(\bq,\bphi_\ell)-B_T(\bv_H,\bphi_\ell)}}{\tnorm{\bphi_\ell}}.
\end{equation*}

For $\ell\ge4s+1$, choose $\chi\in S_1(\cT_H)$ with $0\le\chi\le1$ such that
\begin{equation*}
  \chi=1\quad \text{in }N^{\ell-2s-1}(T),\qquad \chi=0\quad \text{in }\Omega\setminus N^{\ell-2s}(T).
\end{equation*}
By \Cref{lem:cutoff}, $\bw_\ell:=\bq_\chi\in\bW(N^{\ell-s}(T))$. For $K\subset N^{\ell-4}(T)$, we have $N^3(K)\subset N^{\ell-1}(T)$, so the projections agree on $K$ by \eqref{eq:patch-agreement}. For all other $K$ in $\omega$, $\bw_\ell$ vanishes on $N(K)$ since $s=6$. Hence $\bw_\ell\in\bW_{\rm loc}(\omega)$. Also, $\bq-\bw_\ell=\bq_{1-\chi}$ vanishes on $N^{\ell-3s-1}(T)$. Summing \eqref{eq:decay-cutoff} over the remaining elements and applying \Cref{thm:decay} gives
\begin{equation*}
  \tnorm{\bq-\bw_\ell}\lesssim\tnorm{\bq}_{\Omega\setminus N^{\ell-4s-1}(T)}\lesssim\beta_{0}^\ell\tnorm{\bv_H}_T.
\end{equation*}

For $\bphi_\ell\in\bW_{\rm loc}(\omega)$, \eqref{eq:patch-agreement} gives $\QIE\bphi_\ell=\bzero$ on $N^{\ell-s}(T)$. Testing \eqref{eq:pri-ideal-corr} with $(\bI-\QIE)\bphi_\ell\in\bW$ therefore yields
\begin{equation*}
  B(\bq,\bphi_\ell)-B_T(\bv_H,\bphi_\ell)=B(\bq,\QIE\bphi_\ell).
\end{equation*}
By \eqref{eq:fw-energy} and \Cref{thm:decay},
\begin{equation*}
  \abs{B(\bq,\QIE\bphi_\ell)}\lesssim\tnorm{\bq}_{\Omega\setminus N^{\ell-s}(T)}\tnorm{\QIE\bphi_\ell}\lesssim\beta_{0}^\ell\tnorm{\bv_H}_T\tnorm{\bphi_\ell}.
\end{equation*}
For $\ell\le4s$, the estimate follows from \eqref{eq:el-cor-esti} and \Cref{lem:patch-infsup}. Interchanging the arguments of $B$ gives the adjoint estimate.
\end{proof}

To sum over $T$, we assume the overlap bound
\begin{equation}
  \label{eq:overlap}
  \underset{\bx\in\Omega}{\operatorname{ess\,sup}} \#\{T\in\cT_H:\bx\in N^j(T)\}\lesssim(1+j)^3\qquad \forall j\ge0.
\end{equation}
This holds, for instance, on quasi-uniform coarse meshes.

\begin{theorem}
\label{thm:global-loc}
Under \Cref{asp:resolution,asp:patch} and \eqref{eq:overlap}, there exist $C_0>0$ and $\beta\in(0,1)$ independent of $H,\kappa,\ell$ such that
\begin{equation*}
  \tnorm{(\IdC-\cC_\ell)\bv_H}+\tnorm{(\aIdC-\cC_\ell^\star)\bv_H}\le C_0\beta^\ell\tnorm{\bv_H}\qquad \forall\bv_H\in\bV_H.
\end{equation*}
\end{theorem}
\begin{proof}
For each $T\in\cT_H$, set $\be_T=(\IdEC-\LC)\bv_H$. Define
\begin{equation*}
  D_{T,0}:=N^\ell(T),\qquad D_{T,j}:=N^{\ell+j}(T)\setminus N^{\ell+j-1}(T),\quad j\ge1.
\end{equation*}
To restrict the energy components separately, set
\begin{equation*}
  \mathcal J\bv=
  \begin{cases}
    (\curl\bv,\kappa\bv) & \text{for PEC or PMC boundary conditions}, \\
    (\curl\bv,\kappa\bv,\sqrt{\kappa\lambda}\,\bv_t) & \text{for impedance boundary conditions}.
  \end{cases}
\end{equation*}
In the corresponding product $L^2$ space $\mathcal H$, $\norm{\mathcal J\bv}_{\mathcal H}=\tnorm{\bv}$. Let $\bF_{T,j}$ be the restriction of $\mathcal J\be_T$ to $D_{T,j}$, extended by zero in $\mathcal H$. Assign each physical boundary face to the region containing its adjacent element.

By \Cref{thm:localization}, $\norm{\bF_{T,0}}_{\mathcal H}\lesssim\beta_0^\ell\tnorm{\bv_H}_T$. For $j\ge1$, the localized corrector vanishes on $D_{T,j}$, so \Cref{thm:decay} gives
\begin{equation*}
  \norm{\bF_{T,j}}_{\mathcal H}\lesssim\beta_0^{\ell+j-1}\tnorm{\bv_H}_T.
\end{equation*}
Each boundary face has the same overlap count as its adjacent element, so \eqref{eq:overlap} also applies on $\Gamma$. The pointwise Cauchy--Schwarz inequality gives
\begin{equation*}
  \left\|\sum_T\bF_{T,j}\right\|_{\mathcal H}\lesssim(1+\ell+j)^{3/2}\left(\sum_T\norm{\bF_{T,j}}_{\mathcal H}^2\right)^{1/2},\qquad j\ge0.
\end{equation*}
We sum over $j$ and use $\sum_T\tnorm{\bv_H}_T^2=\tnorm{\bv_H}^2$. Absorbing the fixed factor $\beta_0^{-1}$ into the constant gives
\begin{equation*}
  \tnorm{(\IdC-\cC_\ell)\bv_H}\lesssim\beta_0^\ell\sum_{j\ge0}(1+\ell+j)^{3/2}\beta_0^j\tnorm{\bv_H}\lesssim(1+\ell)^{3/2}\beta_0^\ell\tnorm{\bv_H}.
\end{equation*}
The last step uses $1+\ell+j\le(1+\ell)(1+j)$ and $\sum_{j\ge0}(1+j)^{3/2}\beta_0^j<\infty$. For any fixed $\beta\in(\beta_0,1)$, $(1+\ell)^{3/2}\beta_0^\ell\lesssim\beta^\ell$. The same argument applies to the adjoint correctors.
\end{proof}

\subsection{Localized multiscale spaces and stability transfer}
\label{sec:stability-transfer}
The localized trial and test spaces are $\Lms{\bV}:=(\bI-\cC_\ell)\bV_H$ and $\aLms{\bV}:=(\bI-\cC_\ell^\star)\bV_H$, respectively. We seek $\Lms{\bu}\in\Lms{\bV}$ such that
\begin{equation}
  \label{eq:lod}
  B(\Lms{\bu}, \aLms{\bv})=(\bf, \aLms{\bv})\quad \forall \aLms{\bv}\in\aLms{\bV}.
\end{equation}

Since $\bW_{\rm loc}(\omega)$ need not lie in $\bW$, $\QIE(\bI-\cC_\ell)$ may differ from the identity on $\bV_H$. To compare the ideal and localized spaces, we match their coarse projections. Set
\begin{equation}
  \label{eq:localization-parameter}
  \varepsilon_\ell=C_0\beta^\ell.
\end{equation}
By \Cref{thm:global-loc},
\begin{equation}
  \label{eq:global-cor-err}
  \tnorm{(\IdC-\cC_\ell)\bv_H}\le\varepsilon_\ell \tnorm{\bv_H},\qquad \tnorm{(\aIdC-\cC_\ell^\star)\bv_H}\le\varepsilon_\ell\tnorm{\bv_H}
\end{equation}
for every $\bv_H\in\bV_H$. In the energy norm $\tnorm{\cdot}$, set
\begin{equation}
  \label{eq:projection-corrector-constants}
  C_{\bPi}:=\norm{\QIE}_{\bV\to\bV},\qquad C_{\rm cor}:=\max\{\norm{\IdC}_{\bV\to\bV}, \norm{\aIdC}_{\bV\to\bV}\}.
\end{equation}
Both constants are uniform in $H$ and $\kappa$ by \eqref{eq:fw-energy} and \Cref{thm:ideal-infsup}. Let $R_\ell:=\QIE(\bI-\cC_\ell)|_{\bV_H}$. Since $\QIE\IdC=0$, \eqref{eq:global-cor-err} gives $\norm{R_\ell-\bI}_{\bV_H\to\bV_H}\le C_{\bPi}\varepsilon_\ell$. If $C_{\bPi}\varepsilon_\ell<1$, the Neumann series gives
\begin{equation*}
  \norm{R_\ell^{-1}}_{\bV_H\to\bV_H}\le(1-C_{\bPi}\varepsilon_\ell)^{-1}.
\end{equation*}
Thus $\QIE$ maps both $\Ims{\bV}$ and $\Lms{\bV}$ isomorphically onto $\bV_H$. Following \cite[Section~5.2.2, Definition~5.9]{chen_preprint}, define the isomorphism $\cQ_\ell:\Ims{\bV}\to\Lms{\bV}$ by
\begin{equation}
  \label{eq:coarse-preserving-transfer}
  \QIE\cQ_\ell\Ims{\bv}=\QIE\Ims{\bv},\qquad \Ims{\bv}\in\Ims{\bV}.
\end{equation}
The same construction defines $\cQ_\ell^\star:\aIms{\bV}\to\aLms{\bV}$.

For $\bw_H=R_\ell^{-1}\QIE\Ims{\bv}$, we have $\cQ_\ell\Ims{\bv}=(\bI-\cC_\ell)\bw_H$. By \eqref{eq:coarse-preserving-transfer}, the transfer error lies in $\bW$. Since $\IdC$ fixes $\bW$ and vanishes on $\Ims{\bV}$,
\begin{equation*}
  (\bI-\cQ_\ell)\Ims{\bv}=\IdC(\bI-\cQ_\ell)\Ims{\bv}=\IdC(\cC_\ell-\IdC)\bw_H.
\end{equation*}
By \eqref{eq:global-cor-err} and the bound on $R_\ell^{-1}$, $\tnorm{(\bI-\cQ_\ell)\Ims{\bv}}\le C_{\rm cor}\varepsilon_\ell\tnorm{\bw_H}\le\delta_\ell\tnorm{\Ims{\bv}}$, where
\begin{equation}
  \label{eq:transfer-parameter}
  \delta_\ell:=\frac{C_{\rm cor}C_{\bPi}\varepsilon_\ell}{1-C_{\bPi}\varepsilon_\ell},\qquad C_{\bPi}\varepsilon_\ell<1.
\end{equation}
The same bound holds for $\bI-\cQ_\ell^\star$ on $\aIms{\bV}$. Choose an ideal inf--sup bound $\alpha_\infty\gtrsim\gamma(\kappa)$ as in \Cref{lem:ms-infsup} and set
\begin{equation}
  \label{eq:localized-infsup-bound}
  \alpha_\ell:=\frac{\alpha_\infty-M_B\delta_\ell^2}{(1+\delta_\ell)^2}.
\end{equation}

\begin{theorem}
\label{cor:local-stability}
Suppose that \Cref{asp:resolution,asp:patch} and \eqref{eq:overlap} hold. If $C_{\bPi}\varepsilon_\ell<1$, $\delta_\ell<1$ and $M_B\delta_\ell^2<\alpha_\infty$, then
\begin{equation*}
  \inf_{\Lms{\bu}\in\Lms{\bV}\setminus\{\bzero\}} \sup_{\aLms{\bv}\in\aLms{\bV}\setminus\{\bzero\}} \frac{\abs{B(\Lms{\bu},\aLms{\bv})}}{\tnorm{\Lms{\bu}}\tnorm{\aLms{\bv}}}\geq\alpha_\ell>0.
\end{equation*}
Consequently, \eqref{eq:lod} is uniquely solvable.
\end{theorem}

\begin{proof}
We use the argument of \cite[Theorem~5.10]{chen_preprint}. For $\bu_\infty\in\Ims{\bV}$ and $\bv_\infty\in\aIms{\bV}$, set $\be_u=(\bI-\cQ_\ell)\bu_\infty$ and $\be_v=(\bI-\cQ_\ell^\star)\bv_\infty$. Both errors lie in $\bW$, so $B(\bu_\infty,\be_v)=B(\be_u,\bv_\infty)=0$. Hence
\begin{equation*}
  B(\cQ_\ell\bu_\infty,\cQ_\ell^\star\bv_\infty)=B(\bu_\infty,\bv_\infty)+B(\be_u,\be_v).
\end{equation*}
The last term is bounded in modulus by $M_B\delta_\ell^2\tnorm{\bu_\infty}\tnorm{\bv_\infty}$. Both transfers are bijective and have norm at most $1+\delta_\ell$. Taking the supremum over test functions and then the infimum over trial functions gives the bound $\alpha_\ell$ in \eqref{eq:localized-infsup-bound}. The two spaces have the same finite dimension, so \eqref{eq:lod} has a unique solution.
\end{proof}

\subsection{Error estimates}
Let $\Ims{\bu}$ and $\Lms{\bu}$ solve \eqref{eq:ideal-lod} and \eqref{eq:lod} with a bounded conjugate-linear functional $F$ on the right-hand side. Set
\begin{equation*}
  \eta_{\bW}(F):=\sup_{\bw\in\bW\setminus\{\bzero\}} \frac{|F(\bw)|}{\tnorm{\bw}}.
\end{equation*}
\begin{corollary}
\label{col:err-esti}
Under the assumptions of \Cref{cor:local-stability},
\begin{equation}
  \label{eq:lod-err}
  \tnorm{\Ims{\bu}-\Lms{\bu}}\le\left(\delta_\ell+\frac{M_B \delta_\ell^2}{\alpha_\ell (1-\delta_\ell)}\right) \tnorm{\Ims{\bu}}+\frac{\delta_\ell}{\alpha_\ell (1-\delta_\ell)} \eta_{\bW}(F).
\end{equation}
For $F(\bv)=(\bf,\bv)$ with $\bf\in\Hdiv{\Omega}$, assume in addition that $\bf\cdot\bn\in L^2(\Gamma)$ for PMC or impedance boundary conditions. Then
\begin{equation}
  \label{eq:lod-err-volume}
  \eta_{\bW}(F)\lesssim H\norm{\bf}_{\Hdiv{\Omega}}+\mathcal B_H(\bf).
\end{equation}
\end{corollary}
\begin{proof}
Following \cite[Theorem~5.11]{chen_preprint}, set $\bE=\cQ_\ell\Ims{\bu}-\Lms{\bu}$. Use the notation of the preceding proof with $\bu_\infty=\Ims{\bu}$ and $\bv_\ell=\cQ_\ell^\star\bv_\infty$. The two variational equations and the orthogonality relations give
\begin{equation*}
  B(\bE,\bv_\ell)=F(\bv_\infty)-F(\bv_\ell)+B(\be_u,\be_v)=F(\be_v)+B(\be_u,\be_v).
\end{equation*}
Since $\be_v\in\bW$ and $\tnorm{\be_v}\le\delta_\ell\tnorm{\bv_\infty}\le\delta_\ell(1-\delta_\ell)^{-1}\tnorm{\bv_\ell}$, \Cref{cor:local-stability} gives
\begin{equation*}
  \alpha_\ell\tnorm{\bE}\le\frac{\delta_\ell}{1-\delta_\ell}\bigl(\eta_{\bW}(F)+M_B\delta_\ell\tnorm{\Ims{\bu}}\bigr).
\end{equation*}
Adding $\tnorm{\be_u}\le\delta_\ell\tnorm{\Ims{\bu}}$ proves \eqref{eq:lod-err}. The volume load estimate \eqref{eq:lod-err-volume} follows from \eqref{eq:loadkernel}.
\end{proof}

\begin{theorem}
\label{cor:localized-error}
Let the assumptions of \Cref{cor:local-stability} hold and suppose that $\delta_\ell/(1-\delta_\ell)\le\alpha_\ell$. For $\bf\in\Hdiv{\Omega}$, assume also that $\bf\cdot\bn\in L^2(\Gamma)$ in the PMC and impedance cases. Then the solution of \eqref{eq:lod} satisfies
\begin{equation}
  \label{eq:localized-error}
  \tnorm{\bu-\Lms{\bu}}\lesssim H\norm{\bf}_{\Hdiv{\Omega}}+\mathcal B_H(\bf)+C_{\rm st}(\kappa)\delta_\ell\norm{\bf},
\end{equation}
with a constant independent of $H$, $\kappa$, and $\ell$.
\end{theorem}
\begin{proof}
The oversampling condition reduces \eqref{eq:lod-err} to
\begin{equation*}
  \tnorm{\Ims{\bu}-\Lms{\bu}}\le(1+M_B)\delta_\ell\tnorm{\Ims{\bu}}+\eta_{\bW}(F).
\end{equation*}
The triangle inequality, together with \Cref{cor:ideal-stability},
\Cref{thm:ideal-approximation} and \eqref{eq:lod-err-volume},
proves \eqref{eq:localized-error}.
\end{proof}
\begin{remark}
Once $C_{\bPi}\varepsilon_\ell\le1/2$, \eqref{eq:transfer-parameter} gives $\delta_\ell\lesssim\beta^\ell$. Suppose $\gamma(\kappa)\gtrsim\kappa^{-r}$ for some fixed $r\ge0$. Choose $\ell\ge C(1+\log\kappa+|\log H|)$ with $C$ sufficiently large. Then the oversampling conditions in \Cref{cor:local-stability,cor:localized-error} hold and the last term in \eqref{eq:localized-error} is $O(H\norm{\bf})$.
\end{remark}

\subsection{Source correction and the reduced system}
The solution in \eqref{eq:localized-error} has no source correction. To include one, write $F=\sum_{T\in\cT_H}F_T$, where $F_T(\bv)=(\bf,\bv)_T$ for a volume load. For each $T\in\cT_H$, find $\bs_{T,\ell}\in\bW_{\rm loc}(\omega_{T,\ell})$ such that
\begin{equation*}
  B_{\omega_{T,\ell}}(\bs_{T,\ell},\bw)=F_T(\bw)\qquad \forall\bw\in\bW_{\rm loc}(\omega_{T,\ell}),
\end{equation*}
and set $\bs_\ell:=\sum_T\bs_{T,\ell}$ after extension by zero. We then seek $\bu_{\ell,0}\in\Lms{\bV}$ such that
\begin{equation*}
  B(\bu_{\ell,0},\bv_\ell^\star)=F(\bv_\ell^\star)-B(\bs_\ell,\bv_\ell^\star)\qquad \forall \bv_\ell^\star\in\aLms{\bV},
\end{equation*}
and define
\begin{equation}
  \label{eq:sol-src}
  \bu_{H,\mathrm{ms}}^{\ell,\mathrm{src}}:=\bu_{\ell,0}+\bs_\ell.
\end{equation}

The source correction changes only the right-hand side of the reduced system. For each level $j$, define $A_j^{\rm ms}:\bV_H\to\bV_H'$ by
\begin{equation}
  \label{eq:reduced-ms-operator}
  \duality{A_j^{\rm ms}\bu_H}{\bv_H}:=B((\bI-\cC_j)\bu_H,(\bI-\cC_j^\star)\bv_H),\qquad \bu_H,\bv_H\in\bV_H,
\end{equation}
where $\bV_H'$ denotes the conjugate dual. Let $\ell_0\le\ell$. If the matrix at level $\ell_0$ is invertible, we take as left preconditioner
\begin{equation}
  \label{eq:shallow-preconditioner}
  Q_{\ell_0}:=(A_{\ell_0}^{\rm ms})^{-1}:\bV_H'\to\bV_H.
\end{equation}
Each application requires one solve at level $\ell_0$. Appendix~\ref{app:gmres-preconditioning} gives a sufficient condition for uniform convergence of GMRES in the energy inner product.
\section{Fully discrete LOD method}\label{sec:fully-discrete}

Let $\cT_h$ be a shape-regular conforming refinement of $\cT_H$,
and set $\bV_h=\cN_0(\cT_h)\cap\bV$.

\begin{assumption}\label{asp:fine-infsup}
For each wavenumber $\kappa$ under consideration, $h$ is
sufficiently small so that
\[
 \inf_{\bu_h\in\bV_h\setminus\{\bzero\}}
 \sup_{\bv_h\in\bV_h\setminus\{\bzero\}}
 \frac{\abs{B(\bu_h,\bv_h)}}
      {\tnorm{\bu_h}\tnorm{\bv_h}}
 \gtrsim\gamma(\kappa).
\]
\end{assumption}

Following \cite[Section~6.3]{gallistl2018}, we obtain the fully
discrete LOD method by replacing $\bW$ and
$\bW_{\rm loc}(\omega)$ in the corrector problems by $\bW_h:=\bW\cap\bV_h$ and $\bW_{h,\rm loc}(\omega)$ respectively.
\\The projection argument at the end of
\cite[Section~7]{gallistl2018} yields a discrete counterpart of
the regular decomposition in \Cref{lem:decomp}.
With \Cref{lem:fw-commute,lem:fw-stability,lem:fw-trace},
the inf--sup conditions on the discrete kernels and the exponential
decay of the element correctors follow by analogous arguments.
The analysis in \Cref{sec:ideal-lod,sec:localization} thus carries
over with minor modifications to the constants. We therefore state
the following result without proof.

\begin{theorem}\label{thm:fully-discrete-error}
Suppose that \Cref{asp:fine-infsup} and the hypotheses of
\Cref{cor:localized-error} hold. Let $\bu_h$ and
$\bu_{H,h,\mathrm{ms}}^\ell$ denote the fine-scale finite element
solution and the fully discrete LOD solution, respectively. Then
\[
 \tnorm{\bu_h-\bu_{H,h,\mathrm{ms}}^\ell}
 \lesssim H\norm{\bf}_{\Hdiv{\Omega}}
          +\mathcal B_H(\bf)
          +C_{\rm st}(\kappa)\delta_\ell\norm{\bf}.
\]
\end{theorem}
\section{Numerical experiments}
\label{sec:numerics}
We use lowest-order \ned elements of the first family on $\Omega=(0,1)^3$. The coarse and fine meshes have $N^3$ and $n^3$ cubes, respectively. We split each cube into six tetrahedra. In this section, $H=1/N$ and $h=1/n$ denote the cube widths. For the modified FW projection, the Dirichlet faces in each surface vertex star are edge-connected whenever present, as required by \Cref{asp:patch}. 

For $\bv_h\in\bV_h$, we measure the relative error on $\omega\subseteq\Omega$ in the energy norm of \Cref{sec:setting}. We set
\begin{equation*}
  E_\omega(\bv_h):=\frac{\tnorm{\bu_{\rm ref}-\bv_h}_\omega}{\tnorm{\bu_{\rm ref}}_\omega}.
\end{equation*}
In Examples~\ref{ex:impedance} and~\ref{ex:pml}, $\bu_{\rm ref}$ is the fine-mesh Galerkin solution. In Example~\ref{ex:wavenumber}, we use the exact plane wave. We measure the error over $\Omega$ for the impedance problems and over the physical domain for the PML problem.

In Examples~\ref{ex:impedance} and~\ref{ex:wavenumber}, we compare the modified FW projection with that of Chaumont-Frelet and Vohral\'ik (CFV)~\cite{chaumontfrelet2024a}.

\begin{figure}[htbp]
  \centering
  \includegraphics[width=.5\linewidth]{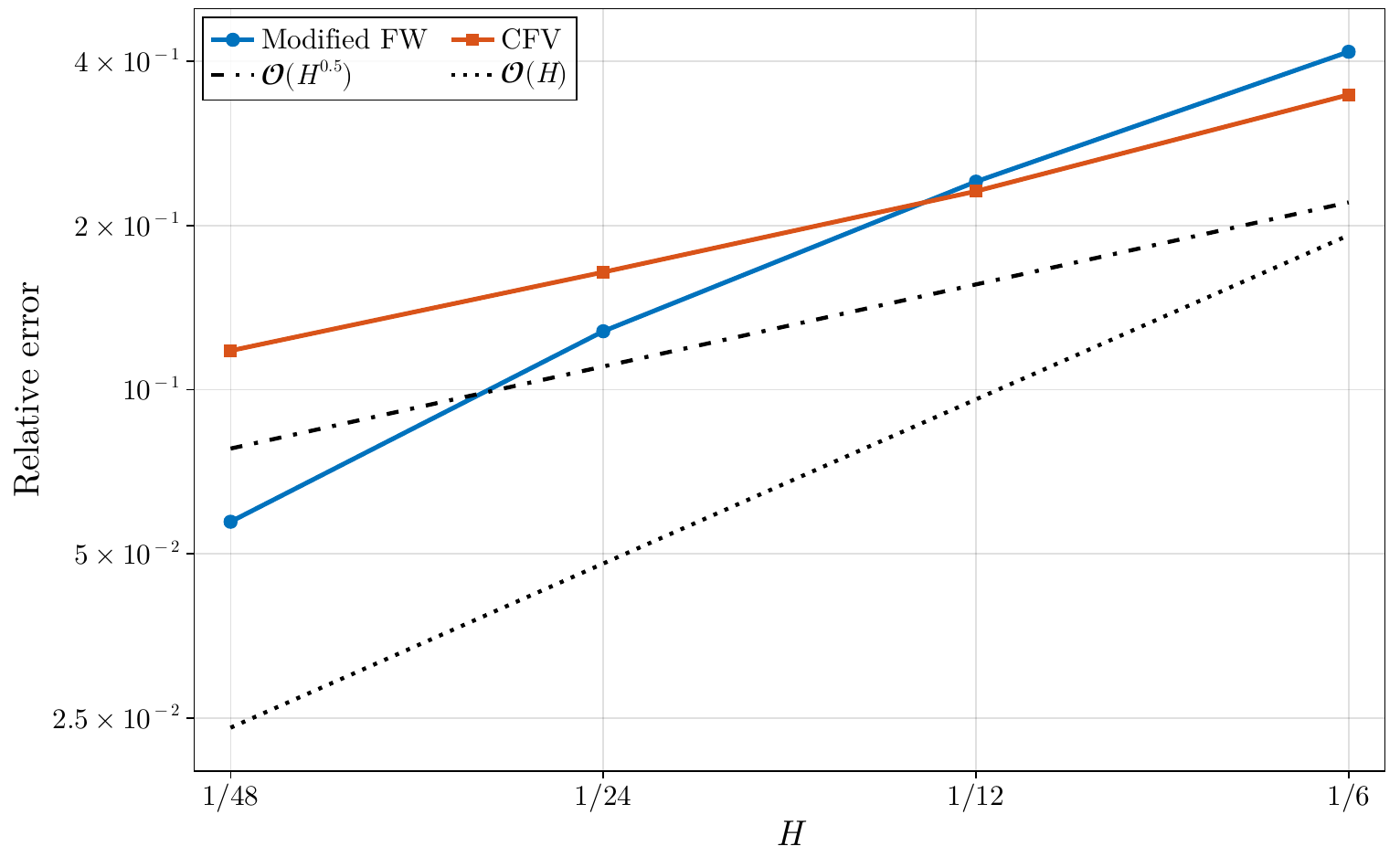}
  \caption{Illustrative comparison of the modified FW and CFV projections for a source with nonzero normal trace.}
  \label{fig:imp-convergence}
\end{figure}

\begin{example}
\label{ex:impedance}
We consider a volume source with nonzero normal trace to examine the boundary term in \eqref{eq:source-boundary}. We impose homogeneous impedance data and take $\beps^{-1}=\bmu=\bI$, $\lambda=1$ and $\kappa=8$. Let
\begin{equation*}
  \bf=\curl(\Psi\be_3),\qquad \Psi(x,y,z)=\sum_{m=1}^{24} \frac{e^{-\sqrt{2}\pi m x}+e^{-\sqrt{2}\pi m(1-x)}}{m} \sin(m\pi y)\sin(m\pi z).
\end{equation*}
On the faces $x=0$ and $x=1$, the normal component of $\bf$ is $-\partial_y\Psi$ and $\partial_y\Psi$, respectively. Differentiation cancels the factor $1/m$, so the modes have comparable amplitudes on these faces.

We fix $h=1/96$ and take $(N,\ell)=(6,1),(12,2),(24,3),(48,4)$. \Cref{fig:imp-convergence} compares the two projections without source correction. Each time we halve $H$, we add one oversampling layer.
\end{example}

\begin{figure}[htbp]
  \centering
  \includegraphics[width=.5\linewidth]{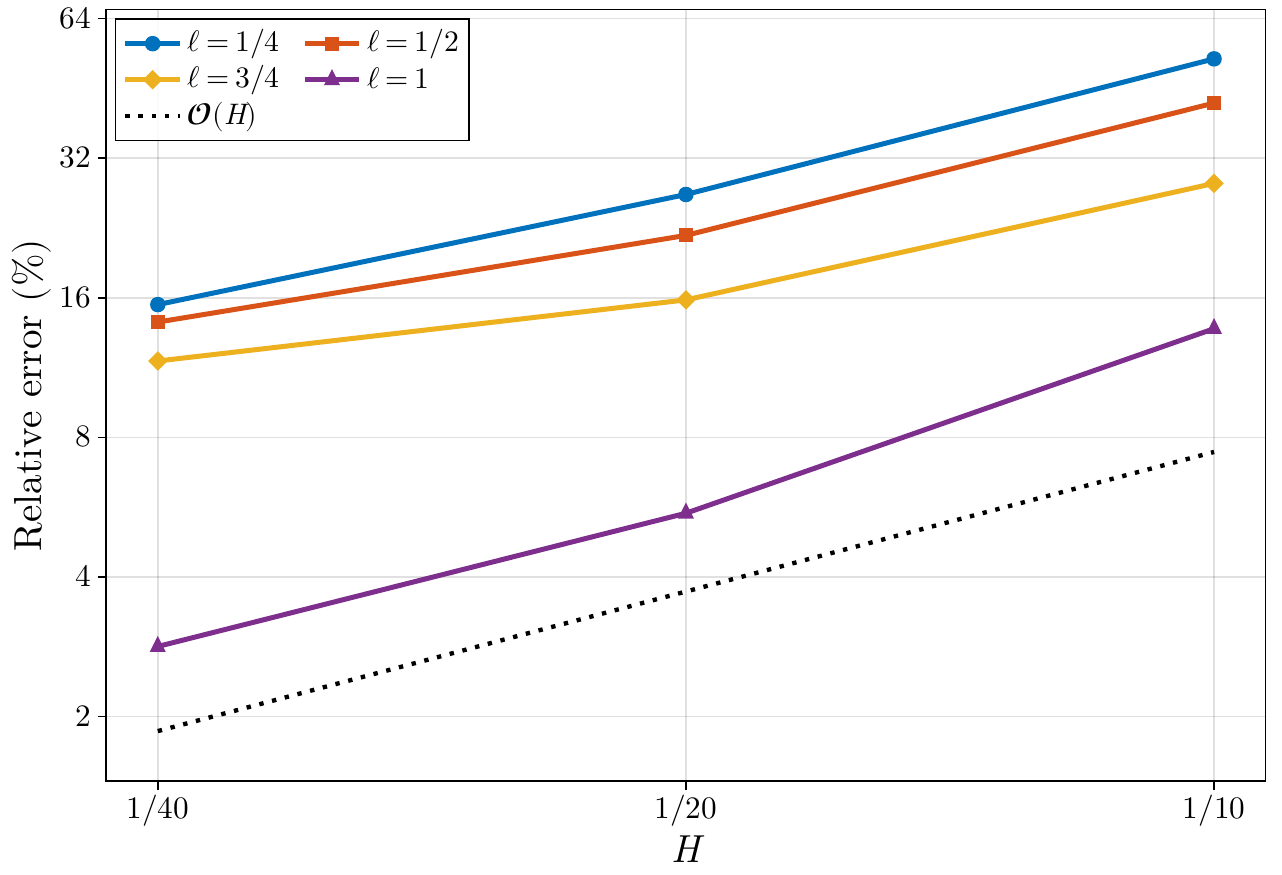}
  \caption{PML problem with a PEC outer boundary. Relative errors in the physical domain at $\kappa=20$ and $H/h=4$.}
  \label{fig:pml-convergence}
\end{figure}

\begin{example}
\label{ex:pml}
We truncate a radiation problem with a Cartesian perfectly matched layer (PML). The physical domain is $\omega=(0.2,0.8)^3$. The PML has thickness $d=0.2$, and we impose $\bu\times\bn=\bzero$ on $\partial\Omega$. We fix $\kappa=20$. For $j=1,2,3$, set
\begin{equation*}
  t_j=\max\{d-x_j,0,x_j-1+d\},\qquad \sigma_j=-\frac{3\log(0.05)}{d}\left(\frac{t_j}{d}\right)^2,\qquad s_j=1+(1+\ii)\frac{\sigma_j}{\kappa}.
\end{equation*}
The coefficients in the Maxwell equation are
\begin{equation*}
  \beps^{-1}=\operatorname{diag}\left(\frac{s_1}{s_2s_3},\frac{s_2}{s_1s_3},\frac{s_3}{s_1s_2}\right),\qquad \bmu=\operatorname{diag}\left(\frac{s_2s_3}{s_1},\frac{s_1s_3}{s_2},\frac{s_1s_2}{s_3}\right).
\end{equation*}
Both reduce to the identity in $\omega$. With $\bc=(1/2,1/2,1/2)^\top$, we choose
\begin{equation*}
  \bf(\bx)=\mathbf{1}_{\{\abs{\bx-\bc}\le0.15\}} ((\bx-\bc)\times\bp),\qquad \bp=(1+0.35\ii,-0.45+0.8\ii,0.6-0.25\ii)^\top.
\end{equation*}
The source is tangential to the sphere and hence has zero normal jump across it.

We take $N=10,20,40$ and $n=4N$. We omit source correction. For $\ell=1$ we use the full patch $N^1(T)$. For smaller supports, we start with the fine tetrahedra in $T$ and add $j$ layers by vertex adjacency. We label these supports by $\ell=j/4$ for $j=1,2,3$. We extend each corrector by zero to $N^1(T)$ and impose the projection constraints there.

For $\ell=1$, the relative errors in $\omega$ are $13.72\%$, $5.49\%$ and $2.83\%$ (\Cref{fig:pml-convergence}). The successive convergence rates are $1.32$ and $0.95$. At $H=1/40$, increasing $\ell$ from $3/4$ to $1$ reduces the error from $11.69\%$ to $2.83\%$.
\end{example}

\begin{figure}[htbp]
  \centering
  \includegraphics[width=.5\linewidth]{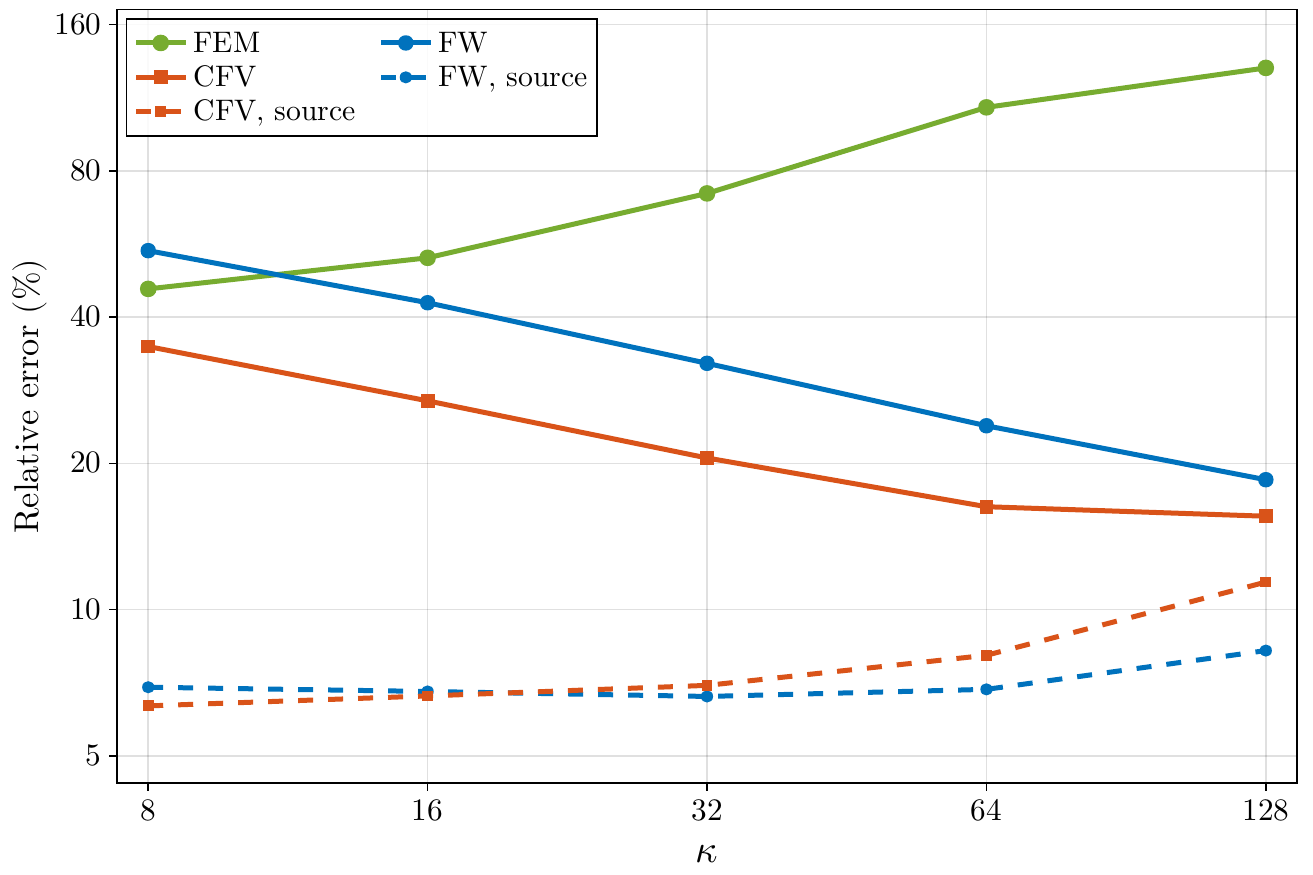}
  \caption{Impedance plane wave at $\kappa H=2$, $\kappa h=1/4$ and $\ell=2$.}
  \label{fig:wavenumber}
\end{figure}

\begin{example}
\label{ex:wavenumber}
We compare the coarse finite element method (FEM) with LOD as the wavenumber increases. We test LOD with and without source correction. We use the coefficients and impedance of Example~\ref{ex:impedance} and prescribe the plane wave
\begin{equation*}
  \bu(\bx)=\bp e^{\ii\kappa\bd\cdot(\bx-\bc)},\qquad \bd=\frac{(1,2,3)^\top}{\sqrt{14}},\qquad \bp=\frac{(1,1,-1)^\top}{\sqrt{3}},
\end{equation*}
where $\bc$ is the center of the cube. Since $\bd\cdot\bp=0$, the volume source vanishes. The impedance data and the corresponding element loads are
\begin{equation*}
  \bg=(\curl\bu)\times\bn-\ii\kappa\bu_t,\qquad F_T(\bv)=\langle\bg,\bv_t\rangle_{\partial T\cap\Gamma}.
\end{equation*}
Only elements with a boundary face contribute to the source correction in \eqref{eq:sol-src}. This example uses nonhomogeneous boundary data, whereas \Cref{cor:localized-error} treats a volume source with homogeneous boundary conditions.

We fix $\ell=2$, $\kappa H=2$ and $\kappa h=1/4$ and take $\kappa=8,16,32,64,128$. The coarse FEM error grows from $45.72\%$ to $130.34\%$ (\Cref{fig:wavenumber}). Without source correction, the error falls from $54.81\%$ to $18.51\%$ for modified FW and from $34.80\%$ to $15.57\%$ for CFV. With source correction, CFV gives smaller errors at $\kappa=8$ and $16$. Modified FW gives smaller errors at the three higher wavenumbers. At $\kappa=128$, the corrected errors are $8.23\%$ for modified FW and $11.39\%$ for CFV.
\end{example}

\begin{figure}[htbp]
  \centering
   \includegraphics[width=\linewidth]{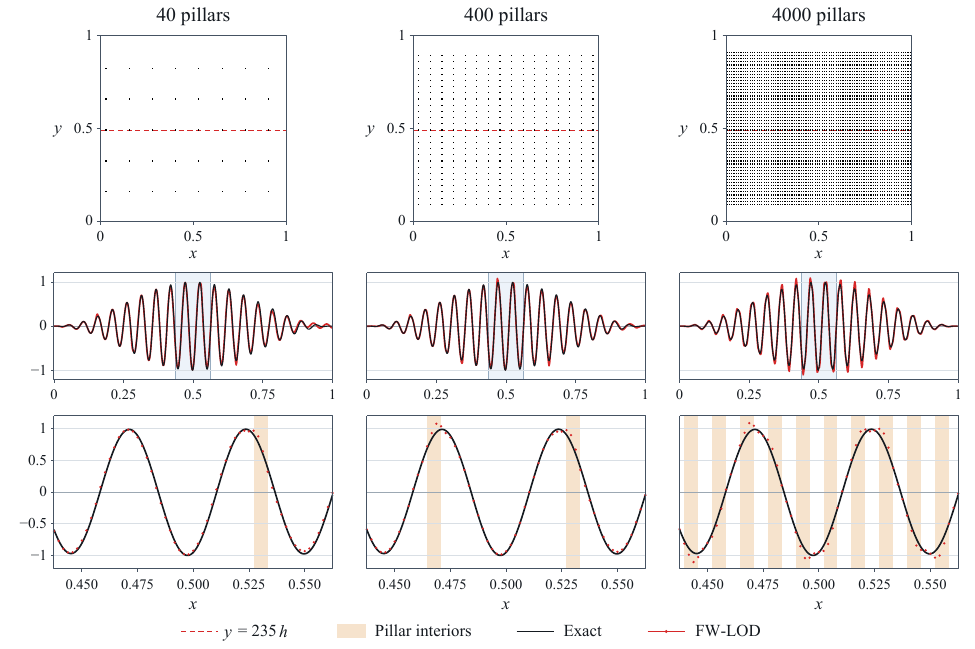}
  \caption{Horizontal cross sections of the three pillar arrays (top), profiles of the exact and LOD solutions along $y=235h$ for $\ell=2$ (middle), and enlargements over $210h\leq x\leq270h$ (bottom). The profiles show the real part of the third component averaged over vertical fine edges from $z=1/2$ to $z=1/2+h$. Shading indicates the pillar interiors.}
  \label{fig:pillars}
\end{figure}

\begin{example}
\label{ex:pillars}
We next test the LOD method in a heterogeneous medium. We set $\kappa=120$ and $\lambda=1$.

\Cref{fig:pillars} shows the three arrays of vertical pillars in the unit cube. Each pillar extends from $z=0$ to $z=1$ and has a square cross section of side length $3h=3H/4$. All material interfaces are aligned with the fine mesh. Let $D$ denote the union of the pillars. We take
\begin{equation*}
  \beps^{-1}=\bI,\qquad \bmu=c(\bx)\bI,\qquad
  c(\bx)=
  \begin{cases}
    6 & \text{in } D,\\
    1 & \text{in } \Omega\setminus D.
  \end{cases}
\end{equation*}
For each array, we choose the volume source so that the exact solution is
\begin{equation*}
  \bu_{\rm ref}(\bx)=\sin^2(\pi x)\sin^2(\pi y)\sin(\pi z)e^{\ii\kappa x}\be_3,
\end{equation*}
which satisfies the homogeneous impedance boundary condition
\begin{equation*}
  (\curl\bu_{\rm ref})\times\bn-\ii\kappa\lambda(\bu_{\rm ref})_t=\bzero
  \qquad\text{on }\Gamma.
\end{equation*}

\Cref{tab:pillars} reports the relative energy errors for $\ell=2$ and $3$. For both values of $\ell$, the errors are about $11\%$ for $40$ and $400$ pillars and increase to about $23.6\%$ for $4000$ pillars. Increasing $\ell$ from $2$ to $3$ reduces the error by $0.68$, $0.36$ and $0.13$ percentage points, respectively. The profiles in \Cref{fig:pillars} show that the LOD solution captures the oscillations of the exact solution even in the densest array.
\end{example}

\begin{table}[htbp]
  \centering
  \caption{Relative energy errors for the three pillar arrays at $\kappa=120$.}
  \label{tab:pillars}
  \smallskip
  \setlength{\tabcolsep}{7pt}
  \begin{tabular}{@{}rcrrr@{}}
    \toprule
    \multicolumn{5}{@{}c@{}}{$\kappa H=1,\quad \dim\bV_H=12{,}225{,}960 \qquad \kappa h=1/4,\quad \dim\bV_h=776{,}219{,}040$} \\
    \midrule
    Pillars & Array & Volume fraction & $\ell=2$ & $\ell=3$ \\
    \midrule
    $40$   & $8\times 5$   & $0.15625\%$ & $11.04\%$ & $10.36\%$ \\
    $400$  & $16\times 25$ & $1.5625\%$  & $11.35\%$ & $10.99\%$ \\
    $4000$ & $80\times 50$ & $15.625\%$  & $23.69\%$ & $23.56\%$ \\
    \bottomrule
  \end{tabular}
\end{table}

\begin{example}
\label{ex:gmres}
We use the plane wave of Example~\ref{ex:wavenumber} with $\kappa H=2$ and $\kappa h=1/4$. Thus $N=\kappa/2$ and $n=4\kappa$. \Cref{tab:iterations} reports iteration counts for left-preconditioned GMRES at depth $\ell_0=1$. The counts range from five to eight over the tested values of $\kappa$ and $\ell$. Appendix~\ref{app:gmres-preconditioning} gives a sufficient condition for uniform convergence with \eqref{eq:shallow-preconditioner} in the energy inner product. The iteration counts alone do not establish this condition.
\end{example}
\begin{table}[H]
    \centering
    \caption{GMRES iterations for the impedance plane wave.}
    \label{tab:iterations}
    \smallskip
    \setlength{\tabcolsep}{7pt}
    \begin{tabular}{@{}rrrrrrr@{}}
        \toprule
        $\kappa$ & $n$ & DoFs & $\ell=2$ & $\ell=3$ & $\ell=4$ & $\ell=5$ \\
        \midrule
        8   & 32  &    229376 & 5 & 6 & -- & -- \\
        16  & 64  &   1835008 & 5 & 6 & 6  & -- \\
        32  & 128 &  14680064 & 6 & 6 & 6  & 6  \\
        64  & 256 & 117440512 & 6 & 7 & 7  & 7  \\
        128 & 512 & 939524096 & 7 & 8 & 8  & 8  \\
        \bottomrule
    \end{tabular}
\end{table}

\section{Concluding remarks}
\label{sec:conc}
The modified FW projections preserve discrete traces on the original tetrahedral mesh. For fixed positive impedance, the boundary nodal functionals give a surface Poincar\'e inequality. It keeps the cutoff estimate uniform as $\kappa H$ tends to zero. It also bounds the contribution of the normal trace of the source by a term of order $H$. For PMC boundary conditions, the energy norm does not control the tangential trace. Our bound for the source contribution is then of order $H^{1/2}$.
 Using local Ritz projections, we can extend the modified Falk–Winther projection to higher-order Nédélec elements. The development of higher-order LOD methods for Maxwell’s equations and the associated higher-order projections is left for future work.

\appendix
\section{Construction and properties of the modified Falk--Winther projections}
\label{app:fw}
We use the patches of \Cref{sec:fw} and extend local weights by zero. For an oriented edge $e=[a,b]$, let $\btau_e$ be the unit tangent from $a$ to $b$. The circulation of a discrete field $\bw$ along $e$ is $\ell_e(\bw)=\int_e\bw\cdot\btau_e\,ds$. On a triangle $G=[a,b,c]$, let $\lambda_a,\lambda_b,\lambda_c$ denote the barycentric coordinates.

On a patch $U$, let $M(U)$ be the space of elementwise constants with mean zero. We denote the lowest-order Raviart--Thomas and Brezzi--Douglas--Marini spaces by $\cRT_0(U)$ and $\mathbf{BDM}_1(U)$, respectively. A ring denotes the subspace with zero normal trace on $\partial U$. We construct the weights over the reals and extend the projections by complex linearity.

\subsection{The lowest-order Falk--Winther projections}
\label{app:fw-classical}
Let $\Pi_{\mathrm{FW}}^V$ and $\bPi_{\mathrm{FW}}^E$ denote the original FW projections \cite[Section~3]{falk2014}. For each vertex $a$, set $Z_a=\mathbf1_{\omega_a}/|\omega_a|$ and define $\mathbf X_a^{\mathrm{FW}}\in\nabla S_1(\omega_a)$ by
\begin{equation*}
  (\nabla s,\mathbf X_a^{\mathrm{FW}})_{\omega_a}=s(a)-(s,Z_a)_{\omega_a}\qquad \forall s\in S_1(\omega_a).
\end{equation*}
The FW nodal value is
\begin{equation}
  \label{eq:fw-classical-node}
  (\Pi_{\mathrm{FW}}^V p)(a)=(p,Z_a)_{\omega_a}+(\nabla p,\mathbf X_a^{\mathrm{FW}})_{\omega_a}.
\end{equation}

For each edge $e=[a,b]$, find $(\mathbf Z_e,r_e)\in\mathring{\cRT}_0(U_e)\times M(U_e)$ such that
\begin{equation*}
  (\mathbf Z_e,\bw)_{U_e}+(r_e,\divv\bw)_{U_e}=0,\qquad (\divv\mathbf Z_e,q)_{U_e}=(Z_a-Z_b,q)_{U_e},
\end{equation*}
for all $(\bw,q)\in\mathring{\cRT}_0(U_e)\times M(U_e)$. Both $\divv\mathbf Z_e$ and $Z_a-Z_b$ belong to $M(U_e)$, so the second equation gives $\divv\mathbf Z_e=Z_a-Z_b$.

The local projection $Q_e\bv\in\cN_0(U_e)$ of \cite[Section~3.1]{falk2014} satisfies
\begin{equation*}
  (\bv-Q_e\bv,\nabla s)_{U_e}=0\quad \forall s\in S_1(U_e),\qquad (\curl(\bv-Q_e\bv),\curl\bw)_{U_e}=0\quad \forall\bw\in\cN_0(U_e).
\end{equation*}
By \cite[Section~3.2]{falk2014} and \cite[Section~8.1]{gallistl2018}, the FW circulation along $e$ is
\begin{equation}
  \label{eq:fw-classical}
  \ell_e(\bPi_{\mathrm{FW}}^E\bv)=\ell_e(Q_e\bv)+(\bv-Q_e\bv,\mathbf Z_e+\mathbf X_b^{\mathrm{FW}}-\mathbf X_a^{\mathrm{FW}})_{U_e}.
\end{equation}

\subsection{Boundary vertices and incident interior edges}
\label{app:fw-vertex}
At an interior vertex $a$, we retain the FW nodal value and set $\mathbf X_a=\mathbf X_a^{\mathrm{FW}}$. At each boundary vertex $a$, choose a face $F_a\subset\omega_a^\Gamma$ and set
\begin{equation*}
  \xi_a=\frac{12\lambda_a-3}{|F_a|},\qquad (\QIV p)(a)=\int_{F_a}p\,\xi_a\,dS.
\end{equation*}
We use a single lifting of $\xi_a$ for all interior edges incident to $a$. Find $(\mathbf X_a,r_a)\in\mathbf{BDM}_1(\omega_a)\times M(\omega_a)$ such that
\begin{equation*}
  (\mathbf X_a,\bw)_{\omega_a}+(r_a,\divv\bw)_{\omega_a}=0,\qquad (\divv\mathbf X_a,q)_{\omega_a}=0,
\end{equation*}
for all $(\bw,q)\in\mathring{\mathbf{BDM}}_1(\omega_a)\times M(\omega_a)$, with
\begin{equation*}
  \mathbf X_a\cdot\bn=
  \begin{cases}
    \xi_a &\text{on }F_a, \\
    0 &\text{on }\partial\omega_a\setminus F_a.
  \end{cases}
\end{equation*}
Since $M(\omega_a)$ consists of all elementwise constants with mean zero, the second equation makes $\divv\mathbf X_a$ constant on $\omega_a$. The divergence theorem and $\int_{F_a}\xi_a\,dS=1$ give $\divv\mathbf X_a=|\omega_a|^{-1}$.

Put $\Delta\mathbf X_a=\mathbf X_a-\mathbf X_a^{\mathrm{FW}}$. Integration by parts and \eqref{eq:fw-classical-node} give, at every vertex,
\begin{equation}
  \label{eq:fw-nodal-value}
  (\QIV p)(a)=(\Pi_{\mathrm{FW}}^V p)(a)+(\nabla p,\Delta\mathbf X_a)_{\omega_a}.
\end{equation}
For each interior edge $e=[a,b]$ we define
\begin{equation}
  \label{eq:fw-increment}
  \ell_e(\QIE\bv)=\ell_e(\bPi_{\mathrm{FW}}^E\bv)+(\bv-Q_e\bv,\Delta\mathbf X_b-\Delta\mathbf X_a)_{U_e}.
\end{equation}
If both endpoints are interior vertices, \eqref{eq:fw-increment} reduces to \eqref{eq:fw-classical}.

\subsection{Boundary edges}
\label{app:fw-boundary}
For $\bv\in\Hcurl{\Omega}$, the tangential trace $\bv_t$ belongs to $\bH^{-1/2}(\curl_\Gamma,\Gamma)$. Its conjugate dual with pivot space $\bL_t^2(\Gamma)$ is $\bH^{-1/2}(\divv_\Gamma,\Gamma)$ \cite[Theorem~4.1 and Lemma~5.6]{buffa2002}. For a boundary edge $e=[a,b]$, we define the circulation by the duality pairing
\begin{equation}
  \label{eq:fw-boundary}
  \ell_e(\QIE\bv)=\duality{\bv_t}{\boldsymbol\zeta_e}_\Gamma.
\end{equation}
We seek a weight $\boldsymbol\zeta_e\in\bH(\divv_\Gamma,\Gamma)$ supported in $\overline{\omega_a^\Gamma\cup\omega_b^\Gamma}$ such that
\begin{equation}
  \label{eq:fw-surface-weight}
  \duality{(\nabla p)_t}{\boldsymbol\zeta_e}_\Gamma=(\QIV p)(b)-(\QIV p)(a)\quad \forall p\in H^1(\Omega),\qquad \duality{\bw_t}{\boldsymbol\zeta_e}_\Gamma=\ell_e(\bw)\quad \forall\bw\in\cN_0(\cT_H).
\end{equation}
By surface integration by parts, the first identity in \eqref{eq:fw-surface-weight} requires $\divv_\Gamma\boldsymbol\zeta_e=\xi_a\mathbf1_{F_a}-\xi_b\mathbf1_{F_b}$.

\smallskip
\noindent\textit{Explicit construction.} We construct a piecewise quadratic weight on the original boundary mesh without solving a surface problem. On a triangle $G=[a,b,c]$, let $\bn_{abc}$ be the unit normal in the direction $(b-a)\times(c-a)$. For the directed edge $[a,b]$, set
\begin{equation*}
  \mathbf D_{G,a,b}(\bx)=\frac{\bx-c}{2|G|}+\frac{4\lambda_a(\bx)}{|G|}(\bx-a)-10\,\bn_{abc}\times\nabla_G(\lambda_a\lambda_b\lambda_c).
\end{equation*}
Direct differentiation gives $\divv_G\mathbf D_{G,a,b}=(12\lambda_a-3)/|G|$. The outward conormal component is $1/|a-b|$ on $[a,b]$ and zero on the other sides. For any lowest-order edge trace $\bw_t$ on $G$,
\begin{equation}
  \label{eq:fw-half}
  (\bw_t,\mathbf D_{G,a,b})_G=\tfrac12\ell_{[a,b]}(\bw).
\end{equation}
To verify \eqref{eq:fw-half}, map $G$ to the reference triangle with vertices $(0,0)$, $(1,0)$ and $(0,1)$ in that order. The covariant and contravariant Piola maps for $\bw_t$ and $\mathbf D_{G,a,b}$ preserve the pairing. The integrals against the reference basis $(1,0)$, $(0,1)$ and $(-y,x)$ are $1/2$, $0$ and $0$, respectively.

The face $F_a$ need not contain $e$. In $\omega_a^\Gamma$, choose a simple chain of edge-adjacent triangles starting at $G_1=F_a$. Stop at the first triangle $G_m$ containing $e$. Write $G_j\cap G_{j+1}=[a,d_j]$ for $j<m$ and set $d_m=b$. Define
\begin{equation*}
  \bL_{a,e}|_{G_j}=
  \begin{cases}
    \mathbf D_{G_1,a,d_1}, & j=1, \\
    \mathbf D_{G_j,a,d_j}-\mathbf D_{G_j,a,d_{j-1}}, & 2\le j\le m.
  \end{cases}
\end{equation*}
For $j\ge2$, the two terms on $G_j$ have the same divergence. Interchanging $a$ and $b$ gives $\bL_{b,e}$ on a chain from $F_b$ to the directed edge $[b,a]$. Set
\begin{equation*}
  \boldsymbol\zeta_e=\bL_{a,e}-\bL_{b,e}.
\end{equation*}
The conormal fluxes cancel across consecutive triangles and on $e$. They vanish on all remaining edges. Thus $\boldsymbol\zeta_e\in\bH(\divv_\Gamma,\Gamma)$ with the prescribed surface divergence. Since the chains have uniformly bounded length, scaling gives $\norm{\boldsymbol\zeta_e}_\Gamma\lesssim1$.

With $\varphi_a$ the nodal basis function at $a$ and $\boldsymbol\psi_e$ the edge basis function with unit circulation on $e$, we assemble the projections as
\begin{equation*}
  \QIV p=\sum_a(\QIV p)(a)\varphi_a,\qquad \QIE\bv=\sum_e\ell_e(\QIE\bv)\boldsymbol\psi_e.
\end{equation*}

\subsection{Proofs of the projection properties}
\label{app:fw-proofs}
\begin{proof}[Proof of \Cref{lem:fw-commute}]
For $p_H\in S_1(\cT_H)$, the FW projection reproduces $p_H$ at every interior vertex. At a boundary vertex $a$, we have $\int_{F_a}\lambda_j\xi_a\,dS=\delta_{aj}$ for each vertex $j$ of $F_a$. Hence $\QIV p_H=p_H$. The two nodal functionals in \eqref{eq:fw-nodal-value} agree on $S_1(\omega_a)$, so
\begin{equation}
  \label{eq:fw-delta-orth}
  (\nabla s,\Delta\mathbf X_a)_{\omega_a}=0\qquad \forall s\in S_1(\omega_a).
\end{equation}
Let $\bv_H\in\cN_0(\cT_H)$. For an interior edge $e$, we have $Q_e\bv_H=\bv_H$ on $U_e$. By \eqref{eq:fw-increment},
\begin{equation*}
  \ell_e(\QIE\bv_H)=\ell_e(\bPi_{\mathrm{FW}}^E\bv_H)=\ell_e(\bv_H).
\end{equation*}

For a boundary edge $e=[a,b]$, apply \eqref{eq:fw-half} on the chain from $F_a$ to $e$. Tangential continuity gives the same circulation along $[a,d_j]$ on $G_j$ and $G_{j+1}$. These contributions cancel in pairs, and $d_m=b$, so
\begin{equation*}
  ((\bv_H)_t,\bL_{a,e})_\Gamma=\tfrac12\ell_{[a,d_1]}(\bv_H)+\tfrac12\sum_{j=2}^m \bigl(\ell_{[a,d_j]}(\bv_H)-\ell_{[a,d_{j-1}]}(\bv_H)\bigr)=\tfrac12\ell_{[a,b]}(\bv_H).
\end{equation*}
The chain from $F_b$ gives $((\bv_H)_t,\bL_{b,e})_\Gamma=\tfrac12\ell_{[b,a]}(\bv_H)=-\tfrac12\ell_e(\bv_H)$. Taking the difference in \eqref{eq:fw-boundary} yields $\ell_e(\QIE\bv_H)=\ell_e(\bv_H)$. Thus $\QIE\bv_H=\bv_H$ by unisolvence.

For each edge $e=[a,b]$, the edge functional and the two endpoint functionals depend only on data on $U_e$. We show that
\begin{equation}
  \label{eq:fw-edge-grad}
  \ell_e(\QIE\nabla p)=(\QIV p)(b)-(\QIV p)(a)\qquad \forall p\in H^1(U_e).
\end{equation}

For an interior edge $e$, the second equation for $Q_e$ gives $\curl Q_e\nabla p=0$. Since $\overline{U_e}$ is contractible, exactness of the discrete sequence \cite[Proposition~3.1]{ernguzmanpotuvohralik2026} gives $Q_e\nabla p\in\nabla S_1(U_e)$. Its contribution to \eqref{eq:fw-increment} vanishes by \eqref{eq:fw-delta-orth}. The commuting property of the FW projections \cite[Section~3]{falk2014} then gives
\begin{equation*}
  \ell_e(\QIE\nabla p)=(\Pi_{\mathrm{FW}}^V p)(b)-(\Pi_{\mathrm{FW}}^V p)(a)+(\nabla p,\Delta\mathbf X_b-\Delta\mathbf X_a)_{U_e}=(\QIV p)(b)-(\QIV p)(a).
\end{equation*}
The local FW identity also follows from \eqref{eq:fw-classical} by integration by parts against $\mathbf Z_e$.

For a boundary edge, extend $\boldsymbol\zeta_e$ by zero to the rest of $\partial U_e$. The conormal fluxes cancel as in Appendix~\ref{app:fw-boundary}, so $\boldsymbol\zeta_e\in\bH(\divv_{\partial U_e},\partial U_e)$ and
\begin{equation*}
  \divv_{\partial U_e}\boldsymbol\zeta_e=\xi_a\mathbf1_{F_a}-\xi_b\mathbf1_{F_b}.
\end{equation*}
For every $\bv\in\Hcurl{\Omega}$, we have
\begin{equation*}
  \duality{\bv_t}{\boldsymbol\zeta_e}_\Gamma=\duality{(\bv|_{U_e})_t}{\boldsymbol\zeta_e}_{\partial U_e}.
\end{equation*}
This holds for smooth fields since $\supp\boldsymbol\zeta_e\subseteq\Gamma\cap\partial U_e$. Density and continuity of the tangential trace give the identity for all $\bv\in\Hcurl{\Omega}$.

For $p\in H^1(U_e)$, the tangential trace $(\nabla p)_t$ is the weak surface gradient of $p|_{\partial U_e}\in H^{1/2}(\partial U_e)$ \cite[Proposition~3.6 and Theorem~4.1]{buffa2002}. Choose smooth $p_n\to p$ in $H^1(U_e)$. Then $\nabla p_n\to\nabla p$ in $\Hcurl{U_e}$ and $p_n\to p$ in $L^2(\partial U_e)$. Since $\divv_{\partial U_e}\boldsymbol\zeta_e\in L^2(\partial U_e)$, we can integrate by parts on the surface for $p_n$ and pass to the limit. This gives
\begin{equation}
  \label{eq:fw-boundary-grad}
  \begin{aligned}
    \ell_e(\QIE\nabla p) &=\duality{(\nabla p)_t}{\boldsymbol\zeta_e}_{\partial U_e}=-\int_{\partial U_e}p\,\divv_{\partial U_e}\boldsymbol\zeta_e\,dS \\
    &=\int_{F_b}p\,\xi_b\,dS-\int_{F_a}p\,\xi_a\,dS=(\QIV p)(b)-(\QIV p)(a).
  \end{aligned}
\end{equation}
Equation~\eqref{eq:fw-boundary-grad} proves \eqref{eq:fw-edge-grad} for boundary edges. For $p\in H^1(\Omega)$, the right-hand side of \eqref{eq:fw-edge-grad} equals $\int_e\nabla\QIV p\cdot\btau_e\,ds=\ell_e(\nabla\QIV p)$. Unisolvence gives \eqref{eq:fw-commute}.
\end{proof}

\begin{proof}[Proof of \Cref{lem:fw-stability}]
Fix $K\in\cT_H$. For each vertex $a$ and edge $e$ of $K$, the patches $\omega_a$ and $U_e$ contain a bounded number of tetrahedra of diameter comparable to $H_K$.

\smallskip
\noindent\textit{Bounds for the weights.} We first show that
\begin{equation}
  \label{eq:fw-weight-bounds}
  \norm{\mathbf X_a^{\mathrm{FW}}}_{\omega_a}+\norm{\Delta\mathbf X_a}_{\omega_a}+\norm{\mathbf Z_e}_{U_e}\lesssim H_K^{-1/2}.
\end{equation}
For $s\in S_1(\omega_a)$ with mean $\bar s$ on $\omega_a$, the inverse and Poincar\'e inequalities give
\begin{equation*}
  \abs{(\nabla s,\mathbf X_a^{\mathrm{FW}})_{\omega_a}}=\abs{s(a)-\bar s}\lesssim H_K^{-3/2}\norm{s-\bar s}_{\omega_a}\lesssim H_K^{-1/2}\norm{\nabla s}_{\omega_a}.
\end{equation*}
Taking $\nabla s=\mathbf X_a^{\mathrm{FW}}$ proves the first bound.

For $U=\omega_a$ or $U=U_e$, every $g\in M(U)$ admits a lifting $\mathbf r_H\in\mathring{\cRT}_0(U)$ with
\begin{equation}
  \label{eq:fw-rt-lift}
  \divv\mathbf r_H=g,\qquad \mathbf r_H\cdot\bn=0\ \text{on }\partial U,\qquad \norm{\mathbf r_H}_U\lesssim H_K\norm{g}_U.
\end{equation}
Choose a rooted spanning tree of the face adjacency graph of $U$. For each child, prescribe the flux toward its parent as the integral of $g$ over the subtree rooted at that child. Set all other fluxes to zero. The net outward flux of each tetrahedron equals the integral of $g$ over it. This holds at the root as well since $\int_U g=0$. Each flux is bounded by $|U|^{1/2}\norm{g}_U$, and each unit-flux basis function has norm $\lesssim H_K^{-1/2}$. This proves \eqref{eq:fw-rt-lift}.

By \eqref{eq:fw-rt-lift} and $\cRT_0(U)\subset\mathbf{BDM}_1(U)$, the divergence maps both spaces with zero normal trace onto $M(U)$. Together with the positive definiteness of the $L^2$ inner product, this gives unique solvability of both saddle point problems after lifting the prescribed normal trace.

For $e=[a,b]$, take $g=Z_a-Z_b$ in \eqref{eq:fw-rt-lift}. Then $\mathbf Z_e-\mathbf r_H$ has zero normal trace and zero divergence. Testing the first equation for $\mathbf Z_e$ with this difference gives
\begin{equation*}
  \norm{\mathbf Z_e}_{U_e}^2=(\mathbf Z_e,\mathbf r_H)_{U_e}\le\norm{\mathbf Z_e}_{U_e}\norm{\mathbf r_H}_{U_e}.
\end{equation*}
Hence $\norm{\mathbf Z_e}_{U_e}\le\norm{\mathbf r_H}_{U_e} \lesssim H_K\norm{Z_a-Z_b}_{U_e}\lesssim H_K^{-1/2}$.

At a boundary vertex $a$, first prescribe the normal component $\xi_a$ on $F_a$ and zero on the other faces of the adjacent tetrahedron. Extend the resulting $\mathbf{BDM}_1$ field $\widetilde{\mathbf X}_a$ by zero to $\omega_a$. Scaling gives
\begin{equation*}
  \norm{\widetilde{\mathbf X}_a}_{\omega_a}\lesssim H_K^{1/2}\norm{\xi_a}_{F_a}\lesssim H_K^{-1/2}.
\end{equation*}
Since $\int_{F_a}\xi_a\,dS=1$, we may take $g=Z_a-\divv\widetilde{\mathbf X}_a\in M(\omega_a)$ in \eqref{eq:fw-rt-lift}. The field $\widetilde{\mathbf X}_a+\mathbf r_H$ has the same divergence and normal trace as $\mathbf X_a$. Testing the first equation for $\mathbf X_a$ with $\mathbf X_a-\widetilde{\mathbf X}_a-\mathbf r_H$ gives
\begin{equation*}
  \norm{\mathbf X_a}_{\omega_a}^2=(\mathbf X_a,\widetilde{\mathbf X}_a+\mathbf r_H)_{\omega_a}.
\end{equation*}
Thus, by \eqref{eq:fw-rt-lift} and the inverse inequality,
\begin{equation*}
  \norm{\mathbf X_a}_{\omega_a}\le\norm{\widetilde{\mathbf X}_a}_{\omega_a}+\norm{\mathbf r_H}_{\omega_a}\lesssim\norm{\widetilde{\mathbf X}_a}_{\omega_a}+H_K\norm{Z_a-\divv\widetilde{\mathbf X}_a}_{\omega_a}\lesssim H_K^{-1/2}.
\end{equation*}
This proves \eqref{eq:fw-weight-bounds} since $\Delta\mathbf X_a=0$ at interior vertices.

\smallskip
\noindent\textit{Nodal projection.} Let $p_K$ be the mean of $p$ on $K$. Comparing means across shared faces and using the element Poincar\'e inequality gives $\norm{p-p_K}_{\omega_a}\lesssim H_K\norm{\nabla p}_{\omega_a}$. By \eqref{eq:fw-classical-node}, \eqref{eq:fw-nodal-value} and \eqref{eq:fw-weight-bounds},
\begin{equation}
  \label{eq:fw-node-mean}
  \abs{(\QIV p)(a)-p_K}\le\abs{(p-p_K,Z_a)_{\omega_a}}+\abs{(\nabla p,\mathbf X_a^{\mathrm{FW}}+\Delta\mathbf X_a)_{\omega_a}}\lesssim H_K^{-1/2}\norm{\nabla p}_{\omega_a}.
\end{equation}
Since $\QIV$ preserves constants, scaling the nodal basis gives
\begin{equation*}
  H_K^{-1}\norm{\QIV p-p_K}_K+\norm{\nabla\QIV p}_K\lesssim H_K^{1/2}\sum_{a\in K}\abs{(\QIV p)(a)-p_K}\lesssim\norm{\nabla p}_{N(K)}.
\end{equation*}
The Poincar\'e inequality on $K$ now yields \eqref{eq:fw-node}.

\smallskip
\noindent\textit{The local FW projection.} Write $Q_e\bv=\nabla s_H+\mathbf r_H$ with $\mathbf r_H\perp\nabla S_1(U_e)$ in $\bL^2(U_e)$. Testing the two equations for $Q_e$ in Appendix~\ref{app:fw-classical} with $s_H$ and $Q_e\bv$, respectively, gives
\begin{equation*}
  \norm{\nabla s_H}_{U_e}^2=(\bv,\nabla s_H)_{U_e},\qquad \norm{\curl Q_e\bv}_{U_e}^2=(\curl\bv,\curl Q_e\bv)_{U_e}.
\end{equation*}
The patch $U_e$ is the extended star of $e$. Exactness and the discrete Poincar\'e inequality on this patch \cite[Propositions~3.1 and~3.2]{ernguzmanpotuvohralik2026} imply
\begin{equation*}
  \norm{\mathbf r_H}_{U_e}\lesssim H_K\norm{\curl\mathbf r_H}_{U_e}=H_K\norm{\curl Q_e\bv}_{U_e}\le H_K\norm{\curl\bv}_{U_e}.
\end{equation*}
Together with $\norm{\nabla s_H}_{U_e}\le\norm{\bv}_{U_e}$ this gives
\begin{equation}
  \label{eq:fw-Qe}
  \norm{Q_e\bv}_{U_e}\lesssim\norm{\bv}_{U_e}+H_K\norm{\curl\bv}_{U_e}.
\end{equation}

\smallskip
\noindent\textit{Decomposition on each edge patch.} Apply Sch\"oberl's regular decomposition \cite[Theorem~1]{schoberl2008} on $U_e$ with empty Dirichlet boundary. Summing the element estimates over $U_e$ gives
\begin{equation*}
  \bv=\bv_H+\nabla q+\bz,\qquad H_K^{-1}\norm{\bz}_{U_e}+\norm{\nabla\bz}_{U_e}\lesssim\norm{\curl\bv}_{U_e},
\end{equation*}
where $\bv_H\in\cN_0(U_e)$, $q\in H^1(U_e)$ and $\bz\in\bH^1(U_e)$. Let $\nabla q_H$ be the $L^2$ projection of $\bv_H$ onto $\nabla S_1(U_e)$. The same discrete Poincar\'e inequality gives
\begin{equation*}
  \norm{\bv_H-\nabla q_H}_{U_e}\lesssim H_K\norm{\curl\bv_H}_{U_e}\le H_K\bigl(\norm{\curl\bv}_{U_e}+\norm{\curl\bz}_{U_e}\bigr)\lesssim H_K\norm{\curl\bv}_{U_e}.
\end{equation*}
Set $p_e=q+q_H$ and $\bw_e=\bz+\bv_H-\nabla q_H$. Choose the additive constant in $p_e$ so that
\begin{equation}
  \label{eq:fw-splitting}
  \bv=\nabla p_e+\bw_e\quad \text{in }U_e,\qquad \int_K p_e\,dx=0.
\end{equation}
The trace inequality for $\bz$ and the inverse trace inequality for $\bv_H-\nabla q_H$ yield
\begin{equation*}
  \norm{(\bw_e)_t}_{\partial U_e}\lesssim H_K^{-1/2}\bigl(\norm{\bz}_{U_e}+\norm{\bv_H-\nabla q_H}_{U_e}\bigr)+H_K^{1/2}\norm{\nabla\bz}_{U_e}.
\end{equation*}
Consequently $\curl\bw_e=\curl\bv$ and
\begin{equation}
  \label{eq:fw-rem}
  \norm{\bw_e}_{U_e}+H_K^{1/2}\norm{(\bw_e)_t}_{\partial U_e}\lesssim H_K\norm{\curl\bv}_{U_e}.
\end{equation}

\smallskip
\noindent\textit{Edge circulations.} Applying the local commuting identity \eqref{eq:fw-edge-grad} to \eqref{eq:fw-splitting}, we obtain
\begin{equation}
  \label{eq:fw-circulation-split}
  \ell_e(\QIE\bv)=(\QIV p_e)(b)-(\QIV p_e)(a)+\ell_e(\QIE\bw_e).
\end{equation}
For an interior edge, substitute \eqref{eq:fw-classical} into \eqref{eq:fw-increment} and use $\mathbf X_a^{\mathrm{FW}}+\Delta\mathbf X_a=\mathbf X_a$ at each endpoint. This gives
\begin{equation*}
  \ell_e(\QIE\bw_e)=\ell_e(Q_e\bw_e)+(\bw_e-Q_e\bw_e,\mathbf Z_e+\mathbf X_b-\mathbf X_a)_{U_e}.
\end{equation*}
For $\bu_H\in\cN_0(U_e)$, scaling gives $\abs{\ell_e(\bu_H)}\lesssim H_K^{-1/2}\norm{\bu_H}_{U_e}$. Hence \eqref{eq:fw-weight-bounds}, \eqref{eq:fw-Qe} and \eqref{eq:fw-rem} imply
\begin{equation*}
  \abs{\ell_e(\QIE\bw_e)}\lesssim H_K^{-1/2}\bigl(\norm{Q_e\bw_e}_{U_e}+\norm{\bw_e}_{U_e}\bigr)\lesssim H_K^{-1/2}\bigl(\norm{\bw_e}_{U_e}+H_K\norm{\curl\bw_e}_{U_e}\bigr)\lesssim H_K^{1/2}\norm{\curl\bv}_{U_e}.
\end{equation*}
For a boundary edge, \eqref{eq:fw-rem} gives $(\bw_e)_t\in\bL_t^2(\partial U_e)$. The pairing in \eqref{eq:fw-boundary} therefore reduces to a surface integral with the weight from Appendix~\ref{app:fw-boundary}.
\begin{equation*}
  \abs{\ell_e(\QIE\bw_e)}=\abs{\int_{\omega_a^\Gamma\cup\omega_b^\Gamma} (\bw_e)_t\cdot\boldsymbol\zeta_e\,dS}\le\norm{(\bw_e)_t}_{\partial U_e}\norm{\boldsymbol\zeta_e}_\Gamma.
\end{equation*}
Thus for every edge of $K$,
\begin{equation}
  \label{eq:fw-circulation-rem}
  \abs{\ell_e(\QIE\bw_e)}\lesssim H_K^{1/2}\norm{\curl\bv}_{U_e}.
\end{equation}

\smallskip
\noindent\textit{The $L^2$ bound.} Since $p_e$ has mean zero on $K$, \eqref{eq:fw-node-mean} at both endpoints gives
\begin{equation*}
  \abs{(\QIV p_e)(b)-(\QIV p_e)(a)}\lesssim H_K^{-1/2}\norm{\nabla p_e}_{U_e}\le H_K^{-1/2}\bigl(\norm{\bv}_{U_e}+\norm{\bw_e}_{U_e}\bigr).
\end{equation*}
Combining this estimate with \eqref{eq:fw-circulation-split}, \eqref{eq:fw-rem} and \eqref{eq:fw-circulation-rem} gives
\begin{equation*}
  \abs{\ell_e(\QIE\bv)}\lesssim H_K^{-1/2}\norm{\bv}_{U_e}+H_K^{1/2}\norm{\curl\bv}_{U_e}.
\end{equation*}
Each unit-circulation basis function satisfies $\norm{\boldsymbol\psi_e}_K\lesssim H_K^{1/2}$. Expanding in the six edge basis functions on $K$ and using $U_e\subseteq N(K)$ gives
\begin{equation*}
  \norm{\QIE\bv}_K\le\sum_{e\subset K}\abs{\ell_e(\QIE\bv)}\norm{\boldsymbol\psi_e}_K\lesssim\sum_{e\subset K}\bigl(\norm{\bv}_{U_e}+H_K\norm{\curl\bv}_{U_e}\bigr)\lesssim\norm{\bv}_{N(K)}+H_K\norm{\curl\bv}_{N(K)}.
\end{equation*}

\smallskip
\noindent\textit{The curl bound.} Orient the edges of a face $F=[a,b,c]$ of $K$ cyclically from $a$ to $b$ to $c$ and back to $a$. Let $\bn_F$ be the corresponding unit normal. Stokes' formula gives
\begin{equation*}
  \int_F\curl\QIE\bv\cdot\bn_F\,dS=\ell_{ab}(\QIE\bv)+\ell_{bc}(\QIE\bv)+\ell_{ca}(\QIE\bv).
\end{equation*}
Each edge in \eqref{eq:fw-circulation-split} has its own potential. Grouping the nodal values by vertex gives
\begin{equation*}
  \begin{aligned}
    &(\QIV p_{ab})(b)-(\QIV p_{ab})(a)+(\QIV p_{bc})(c)-(\QIV p_{bc})(b)+(\QIV p_{ca})(a)-(\QIV p_{ca})(c) \\
    &\quad=(\QIV(p_{ca}-p_{ab}))(a)+(\QIV(p_{ab}-p_{bc}))(b)+(\QIV(p_{bc}-p_{ca}))(c).
  \end{aligned}
\end{equation*}
At $a$, both $U_{ca}$ and $U_{ab}$ contain $\omega_a$. On this patch,
\begin{equation*}
  \bv=\nabla p_{ca}+\bw_{ca}=\nabla p_{ab}+\bw_{ab}.
\end{equation*}
Thus $\nabla(p_{ca}-p_{ab})=\bw_{ab}-\bw_{ca}$ on $\omega_a$. Both potentials have mean zero on $K$. Applying \eqref{eq:fw-node-mean} to their difference and using \eqref{eq:fw-rem}, we obtain
\begin{equation*}
  \abs{(\QIV(p_{ca}-p_{ab}))(a)}\lesssim H_K^{-1/2}\norm{\nabla(p_{ca}-p_{ab})}_{\omega_a}\le H_K^{-1/2}\bigl(\norm{\bw_{ab}}_{\omega_a}+\norm{\bw_{ca}}_{\omega_a}\bigr)\lesssim H_K^{1/2}\norm{\curl\bv}_{N(K)}.
\end{equation*}
The same bound holds at $b$ and $c$. Using \eqref{eq:fw-circulation-rem} for the three remaining circulations gives
\begin{equation*}
  \abs{\int_F\curl\QIE\bv\cdot\bn_F\,dS}\lesssim H_K^{1/2}\norm{\curl\bv}_{N(K)}.
\end{equation*}
The face fluxes determine the constant vector $\curl\QIE\bv$ on $K$. Scaling from the reference tetrahedron gives
\begin{equation*}
  \norm{\curl\QIE\bv}_K\lesssim H_K^{-1/2}\sum_{F\subset\partial K} \abs{\int_F\curl\QIE\bv\cdot\bn_F\,dS}\lesssim\norm{\curl\bv}_{N(K)}. \qedhere
\end{equation*}
\end{proof}

\begin{proof}[Proof of \Cref{lem:fw-trace}]
The boundary nodal and edge functionals depend only on the scalar and tangential traces, respectively. If $p|_\Gamma=p_H|_\Gamma$, then at each boundary vertex $a$,
\begin{equation*}
  (\QIV p)(a)=\int_{F_a}p_H\,\xi_a\,dS=(\QIV p_H)(a)=p_H(a).
\end{equation*}
Likewise, if $\bv_t=(\bv_H)_t$, then on each boundary edge $e$,
\begin{equation*}
  \ell_e(\QIE\bv)=\duality{(\bv_H)_t}{\boldsymbol\zeta_e}_\Gamma=\ell_e(\QIE\bv_H)=\ell_e(\bv_H).
\end{equation*}
The last equality in each case follows from \Cref{lem:fw-commute}. On each boundary triangle, the three nodal values determine the affine trace and the three edge circulations determine the discrete tangential trace. This proves both trace identities.

Let $F$ be a boundary face of $K$. For each vertex $a$ and edge $e$ of $F$, the weights $\xi_a$ and $\boldsymbol\zeta_e$ are supported in $\overline{\omega_F^\Gamma}$. Since $\norm{\xi_a}_{F_a}\lesssim H_K^{-1}$ and $\norm{\boldsymbol\zeta_e}_\Gamma\lesssim1$, we obtain
\begin{equation*}
  \abs{(\QIV p)(a)}\le\norm{p}_{F_a}\norm{\xi_a}_{F_a}\lesssim H_K^{-1}\norm{p}_{\omega_F^\Gamma},\qquad \abs{\ell_e(\QIE\bv)}\le\norm{\bv_t}_{\omega_F^\Gamma} \norm{\boldsymbol\zeta_e}_\Gamma\lesssim\norm{\bv_t}_{\omega_F^\Gamma}
\end{equation*}
whenever the tangential trace is square integrable. The basis functions satisfy $\norm{\varphi_a}_F\lesssim H_K$ and $\norm{(\boldsymbol\psi_e)_t}_F\lesssim1$. Thus
\begin{equation*}
  \norm{\QIV p}_F\le\sum_{a\in F}\abs{(\QIV p)(a)}\norm{\varphi_a}_F\lesssim\norm{p}_{\omega_F^\Gamma},\qquad \norm{(\QIE\bv)_t}_F\le\sum_{e\subset F}\abs{\ell_e(\QIE\bv)}\norm{(\boldsymbol\psi_e)_t}_F\lesssim\norm{\bv_t}_{\omega_F^\Gamma}.
\end{equation*}

Finally, suppose $p|_{\omega_F^\Gamma}\in H^1(\omega_F^\Gamma)$ and let $\bar p$ be its mean on $\omega_F^\Gamma$. This patch consists of a bounded number of edge-connected triangles of diameter comparable to $H_K$. Comparing means across common edges and applying the Poincar\'e inequality on each triangle gives
\begin{equation*}
  \norm{p-\bar p}_{\omega_F^\Gamma}\lesssim H_K\norm{\nabla_\Gamma p}_{\omega_F^\Gamma}.
\end{equation*}
Since $\QIV$ preserves constants, \eqref{eq:fw-traces} and the inverse inequality on $F$ yield
\begin{align*}
  \norm{p-\QIV p}_F &\le\norm{p-\bar p}_F+\norm{\QIV(p-\bar p)}_F\lesssim\norm{p-\bar p}_{\omega_F^\Gamma}, \\
  \norm{\nabla_\Gamma\QIV p}_F &\lesssim H_K^{-1}\norm{\QIV(p-\bar p)}_F\lesssim H_K^{-1}\norm{p-\bar p}_{\omega_F^\Gamma}.
\end{align*}
Combining these bounds with the triangle inequality for $\nabla_\Gamma(p-\QIV p)$ proves \eqref{eq:fw-surface}.
\end{proof}

\section{Field-of-values analysis and GMRES convergence}
\label{app:gmres-preconditioning}
We assume the hypotheses of \Cref{thm:global-loc}. On $\bV_H$ we use the energy inner product $(\cdot,\cdot)_E$ and its norm $\tnorm{\cdot}$. We equip $\bV_H'$ with the corresponding dual norm. For $j\in\{\ell,\ell_0\}$, set
\begin{equation}
  \label{eq:app-corrected-map-bound}
  M_j:=\max\{\norm{\bI-\cC_j}_{\bV_H\to\bV}, \norm{\bI-\cC_j^\star}_{\bV_H\to\bV}\}.
\end{equation}
Then $M_j\le1+C_{\rm cor}+\varepsilon_j$ by \eqref{eq:global-cor-err}. To bound the inverse in \eqref{eq:shallow-preconditioner}, let
\begin{equation}
  \label{eq:app-coarse-infsup}
  \alpha_{\ell_0}^{c}:=\inf_{\bu_H\in\bV_H\setminus\{\bzero\}} \sup_{\bv_H\in\bV_H\setminus\{\bzero\}} \frac{\abs{\duality{A_{\ell_0}^{\rm ms}\bu_H}{\bv_H}}}{\tnorm{\bu_H}\tnorm{\bv_H}}.
\end{equation}
Under the assumptions of \Cref{cor:local-stability} at level $\ell_0$, the trial and test maps are isomorphisms onto the corresponding multiscale spaces. Since $\QIE\IdC=0$, \eqref{eq:global-cor-err} gives
\begin{equation*}
  \tnorm{(\bI-\cC_{\ell_0})\bv_H}\geq\frac{1-C_{\bPi}\varepsilon_{\ell_0}}{C_{\bPi}} \tnorm{\bv_H},
\end{equation*}
with the same bound for the adjoint map. Consequently,
\begin{equation}
  \label{eq:app-inverse-stability}
  \alpha_{\ell_0}^{c}\geq\alpha_{\ell_0} \left(\frac{1-C_{\bPi}\varepsilon_{\ell_0}}{C_{\bPi}}\right)^2>0,\qquad \norm{Q_{\ell_0}}_{\bV_H'\to\bV_H}\leq(\alpha_{\ell_0}^{c})^{-1}.
\end{equation}

\begin{theorem}
\label{thm:preconditioner-fov}
Let $\ell\ge\ell_0$. Suppose that the assumptions of \Cref{cor:local-stability} hold at level $\ell_0$ and that \eqref{eq:global-cor-err} holds at both levels. Set
\begin{equation}
  \label{eq:app-preconditioner-perturbation}
  \eta_{\ell,\ell_0}:=\frac{M_B(M_\ell+M_{\ell_0})}{\alpha_{\ell_0}^{c}} (\varepsilon_\ell+\varepsilon_{\ell_0}).
\end{equation}
If $\eta_{\ell,\ell_0}<1$, then $T_{\ell,\ell_0}:=Q_{\ell_0}A_\ell^{\rm ms}$ satisfies
\begin{equation}
  \label{eq:app-preconditioned-distance}
  \norm{T_{\ell,\ell_0}-\bI}_{\bV_H\to\bV_H}\leq\eta_{\ell,\ell_0},
\end{equation}
and, for every $\bu_H\in\bV_H$,
\begin{equation}
  \label{eq:app-fov-estimates}
  \Real(T_{\ell,\ell_0}\bu_H,\bu_H)_E\geq(1-\eta_{\ell,\ell_0})\tnorm{\bu_H}^2,\qquad \tnorm{T_{\ell,\ell_0}\bu_H}\leq(1+\eta_{\ell,\ell_0})\tnorm{\bu_H}.
\end{equation}
Thus the field of values of $T_{\ell,\ell_0}$ in the energy inner product lies at distance at least $1-\eta_{\ell,\ell_0}$ from the origin.
\end{theorem}

\begin{proof}
By \eqref{eq:global-cor-err} and the triangle inequality,
\begin{equation*}
  \norm{\cC_\ell-\cC_{\ell_0}}_{\bV_H\to\bV}\leq\varepsilon_\ell+\varepsilon_{\ell_0},\qquad \norm{\cC_\ell^\star-\cC_{\ell_0}^\star}_{\bV_H\to\bV}\leq\varepsilon_\ell+\varepsilon_{\ell_0}.
\end{equation*}
Subtracting the reduced forms in \eqref{eq:reduced-ms-operator} gives
\begin{equation*}
  \duality{(A_\ell^{\rm ms}-A_{\ell_0}^{\rm ms})\bu_H}{\bv_H}=B((\cC_{\ell_0}-\cC_\ell)\bu_H, (\bI-\cC_\ell^\star)\bv_H)+B((\bI-\cC_{\ell_0})\bu_H, (\cC_{\ell_0}^\star-\cC_\ell^\star)\bv_H).
\end{equation*}
Continuity of $B$ and \eqref{eq:app-corrected-map-bound} therefore yield
\begin{equation*}
  \norm{A_\ell^{\rm ms}-A_{\ell_0}^{\rm ms}}_{\bV_H\to\bV_H'}\leq M_B(M_\ell+M_{\ell_0})(\varepsilon_\ell+\varepsilon_{\ell_0}).
\end{equation*}
Since $T_{\ell,\ell_0}-\bI=Q_{\ell_0}(A_\ell^{\rm ms}-A_{\ell_0}^{\rm ms})$, \eqref{eq:app-inverse-stability} gives \eqref{eq:app-preconditioned-distance}. The Cauchy--Schwarz and triangle inequalities now give \eqref{eq:app-fov-estimates}.
\end{proof}

By the classical GMRES convergence analysis in
\cite{eisenstat1983}, \eqref{eq:app-fov-estimates} yields
an upper bound for the GMRES convergence factor in the energy
inner product that is independent of the mesh size $H$ and
the wavenumber $\kappa$, provided that
$\eta_{\ell,\ell_0}\leq\eta_*<1$ uniformly.

\section*{Acknowledgements}
The authors thank Pratyush Potu (Brown University) for helpful discussions. This work was supported by the National Key Research and Development Project of China under Grant No.~2024YFA1012600. Huangxin Chen was also supported by the National Natural Science Foundation of China under Grant Nos.~12471345 and~12526102 and by the Fujian Provincial Natural Science Foundation of China under Grant No.~2026J011002.

\emergencystretch=1.5em

\end{document}